\documentclass[12pt]{amsart}

\usepackage[margin=1.1in]{geometry}
\usepackage{amsmath,amssymb,amsthm}
\usepackage{enumitem}
\usepackage{xcolor}
\usepackage[colorlinks=true,linkcolor=blue!50!black,citecolor=green!35!black,urlcolor=blue!50!black]{hyperref}

\newtheorem{theorem}{Theorem}[section]
\newtheorem{proposition}[theorem]{Proposition}
\newtheorem{lemma}[theorem]{Lemma}
\newtheorem{corollary}[theorem]{Corollary}
\theoremstyle{definition}
\newtheorem{definition}[theorem]{Definition}

\theoremstyle{remark}
\newtheorem{remark}[theorem]{Remark}
\numberwithin{equation}{section}

\newcommand{\Hn}{\mathbb{H}^n}
\newcommand{\R}{\mathbb{R}}
\newcommand{\C}{\mathbb{C}}
\newcommand{\N}{\mathbb{N}}
\newcommand{\cL}{\mathcal{L}}
\newcommand{\cT}{\mathcal{T}}
\newcommand{\cV}{\mathcal{V}}
\newcommand{\nH}{\nabla_{H}}
\newcommand{\Sob}{S^{1,2}}
\newcommand{\eps}{\varepsilon}
\renewcommand{\Re}{\operatorname{Re}}
\renewcommand{\Im}{\operatorname{Im}}
\newcommand{\dd}{\,\mathrm{d}}

\newcommand{\Hess}{\operatorname{Hess}}
\newcommand{\dist}{\operatorname{dist}}
\newcommand{\DNpot}{\Lambda^{\mathrm S}}
\newcommand{\DNcond}{\Lambda^{\mathrm C}}

\begin{document}

\title{The Calder\'on problem for the Heisenberg sub-Laplacian}
\author{Nurlan S. Dairbekov}
\thanks{This research is funded by the Science Committee of the
  Ministry of Science and Higher Education of the Republic of
Kazakhstan (Grant No. BR28713025).}
\address{Narxoz University, Almaty (Kazakhstan)}
\email{nurlan.dairbekov@narxoz.kz}

\begin{abstract}
  Let $\Omega$ be a bounded domain in the Heisenberg group $\Hn$ and
  let $\cL$ be its sub-Laplacian. We study the recovery of a bounded
  real potential
  $q$ from the weak Dirichlet-to-Neumann map of $-\cL+q$. The
  linearization at $q=0$ is
  injective, and on smooth domains the map determines the full
  boundary jet of $q$ where $q$ is smooth. Uniqueness holds if the
  difference of two smooth potentials is quasianalytic along lines in
  one direction, if both potentials are independent of the central
  variable $t$, and, on smooth domains, if one is independent of $t$
  and the other is monotone in $t$. A single measurement distinguishes
  ordered potentials if the smaller Dirichlet operator is positive
  definite, and it controls $\|q_2-q_1\|_{L^1(\Omega)}$ when $0\le
  q_1\le q_2\le M$. For
  the conductivity equation we
  prove analogues of all these results except the ordered case. These
  are proved directly, although the usual reduction of the
  conductivity equation to the Schr\"odinger equation via the
  Liouville substitution works as well as in the Euclidean case.
  Uniqueness for arbitrary bounded real potentials with
  well-defined Dirichlet-to-Neumann maps remains open.
\end{abstract}

\maketitle

\section{Introduction}\label{sec:intro}

\subsection{The problem}
Let $\Hn\cong\R^{2n+1}$ be the Heisenberg group with coordinates
$(x,y,t)$ and left-invariant
horizontal vector fields
\begin{equation}\label{eq:frame}
  X_j=\partial_{x_j}+2y_j\partial_t,\qquad
  Y_j=\partial_{y_j}-2x_j\partial_t,\qquad j=1,\dots,n,
\end{equation}
and let $\cL=\sum_{j=1}^n(X_j^2+Y_j^2)$ be the sub-Laplacian. Let
$\Omega\subset\Hn$ be a bounded
domain and $q\in L^\infty(\Omega)$ real-valued. If $0$ is not a
Dirichlet eigenvalue of $-\cL+q$,
the problem
\begin{equation}\label{eq:dirichlet}
  (-\cL+q)u=0\quad\text{in }\Omega,\qquad u=g\quad\text{on }\partial\Omega
\end{equation}
is uniquely solvable for data in the quotient trace space of the
horizontal Sobolev
space $\Sob(\Omega)$. We denote its weak Dirichlet-to-Neumann (DN)
map by $\DNpot_q$
(Section~\ref{sec:prelim}). On a smooth boundary patch with Euclidean
outer unit normal
$\nu$ and Euclidean surface measure, set
$N_H=(\langle\nu,V_j\rangle)_{j=1}^{2n}$,
where $V_1,\ldots,V_{2n}$ are the horizontal fields in
\eqref{eq:frame}. For a smooth
solution the conormal flux density is $\nH u\cdot N_H$, with $\nH
u=(V_1 u,\dots, V_{2n} u)$ the horizontal gradient, so that formally
$\DNpot_q f=\nH u\cdot N_H$ on this boundary patch.
The \emph{Calder\'on problem} for $\cL$ asks whether $\DNpot_{q_1}=\DNpot_{q_2}$
implies $q_1=q_2$.

Calder\'on introduced the conductivity inverse problem and studied
its linearization
\cite{Cal80}. In Euclidean dimension at least three, Sylvester and
Uhlmann constructed
complex geometrical optics (CGO) solutions with linear phases
\cite{SU87}. In the plane,
Bukhgeim introduced the quadratic-phase construction \cite{Buk08},
and Bl\aa sten,
Imanuvilov and Yamamoto proved uniqueness for $L^p$ potentials with $p>2$
\cite[Theorem~2.2]{BIY15}. Limiting Carleman weights give a CGO construction for
partial boundary data and for conformally transversally anisotropic
geometries under
hypotheses on the transversal manifold \cite{DKSU09,DKLS16,KSU07}.

The principal symbol of $-\cL$ annihilates the contact covector at
every point. A
boundary point is characteristic when its conormal lies in this
kernel. Near such
points solutions may lose regularity \cite{Jer81}. There is a
separate obstruction
to using a horizontal linear function as a limiting Carleman weight.
For example,
put $\varphi=x_1$, $h_{X_j}=\xi(X_j)$, $h_{Y_j}=\xi(Y_j)$ and
$\sigma=\xi(\partial_t)$. The principal symbol of $-\cL$ is
$p(\xi)=\sum_j \big(h^2_{X_j}+h^2_{Y_j}\big)$
and $p(\xi+i\,d\varphi)=a+ib$, where the real and imaginary parts are
\[
  a=\sum_j(h_{X_j}^2+h_{Y_j}^2)-1,\qquad b=2h_{X_1}.
\]
With the convention $\{h_V,h_W\}=h_{[V,W]}$, the relation
$[Y_1,X_1]=4\partial_t$ gives
$\{a,b\}=4h_{Y_1}\{h_{Y_1},h_{X_1}\}=16\sigma h_{Y_1}$. At any base
point one can choose
a covector with $h_{Y_1}=1$,
all other horizontal
components zero, and $\sigma=1$. Then $a=b=0$ and $\{a,b\}\ne0$,
which violates the
limiting-weight condition \cite[(2.3)]{DKSU09}, as does every nonzero
horizontal linear weight by unitary rotation and
scaling. For boundary determination, Section~\ref{sec:boundary} constructs
a local complex phase at the identity when it is a non-characteristic boundary
point. Left translation gives the corresponding phase at any such point.

We are unaware of earlier results on the recovery of a scalar
potential or horizontal
conductivity from the stationary DN map for the local Heisenberg
sub-Laplacian on a
bounded domain.

\subsection{Main results}
Throughout, $\Omega\subset\Hn$ is a bounded domain (open and
connected), potentials are
real-valued, and ``$0$ is not a Dirichlet eigenvalue'' refers to
$-\cL+q_j$ on $\Sob_0(\Omega)$
(Definition~\ref{def:eigen}). When $\partial\Omega$ is smooth with
defining function $\rho$, a
point $x\in\partial\Omega$ is \emph{characteristic} if
$\nH\rho(x)=0$, and we write
$\Gamma\subset\partial\Omega$ for the set of non-characteristic
points; $\Gamma$ is open and dense in
$\partial\Omega$ (Lemma~\ref{lem:Gamma}).

\begin{theorem}[linearization]\label{thm:linear}
  Let $n\ge1$ and $f\in L^1(\Omega)$. If $\int_\Omega f\,u_1u_2\dd
  x=0$ for all polynomials $u_1,u_2$ with
  $\cL u_1=\cL u_2=0$, then $f=0$. Consequently the Fr\'echet
  derivative of $q\mapsto\DNpot_q$ at
  $q=0$ is injective on $L^\infty(\Omega)$, and small potentials in
  any fixed finite-dimensional
  subspace of $L^\infty(\Omega)$ are determined by their DN maps,
  with a Lipschitz estimate
  \textup{(}Corollary~\ref{cor:finitedim}\textup{)}.
\end{theorem}

\begin{theorem}[boundary determination]\label{thm:boundary}
  Let $\partial\Omega$ be smooth, let $q_1,q_2\in L^\infty(\Omega)$
  with $0$ not a Dirichlet eigenvalue,
  and assume $\DNpot_{q_1}=\DNpot_{q_2}$. Let $U\subset\Hn$ be open.
  \begin{enumerate}[label=\textup{(\alph*)}]
    \item If $q_1,q_2$ extend continuously to $U\cap\overline\Omega$,
      then $q_1=q_2$ on $U\cap\partial\Omega$.
    \item If $q_1,q_2$ are smooth up to the boundary on
      $U\cap\overline\Omega$, then all derivatives of
      $q_1-q_2$ vanish on $U\cap\partial\Omega$.
  \end{enumerate}
\end{theorem}

\begin{theorem}[quasianalyticity in one direction]\label{thm:quasianalytic}
  Let $\partial\Omega$ be smooth, let $q_1,q_2\in
  C^\infty(\overline\Omega)$ with $0$ not a Dirichlet eigenvalue,
  and assume $\DNpot_{q_1}=\DNpot_{q_2}$. Suppose there is
  $e\in\R^{2n+1}\setminus\{0\}$ such that for
  every line $\ell$ parallel to $e$ and every connected component $I$
  of $\ell\cap\Omega$, the
  restriction $(q_1-q_2)|_I$ extends real-analytically to an open
  segment containing
  $\overline I$. Then $q_1=q_2$. The same conclusion holds if on each
  segment the
  difference has an extension in a quasianalytic Denjoy--Carleman
  class. In particular,
  it suffices for the two potentials to admit extensions in a common
  such class on each segment.
\end{theorem}

For $e$ in the central direction this covers, for instance,
potentials that are polynomials or trigonometric
polynomials in $t$ with $C^\infty$ coefficients depending on $(x,y)$,
and more generally any
smooth potential that is real-analytic in $t$ up to the boundary,
with no restriction on the
size of the domain of analyticity.

\begin{theorem}[potentials independent of $t$]\label{thm:tindep}
  Let $n\ge1$, and let $q_1,q_2\in L^\infty(\Omega)$ be independent
  of $t$, i.e.\
  $q_j(x,y,t)=Q_j(x,y)$, with $0$ not a Dirichlet eigenvalue. If
  $\DNpot_{q_1}=\DNpot_{q_2}$, then
  $q_1=q_2$.
\end{theorem}

For $q_1,q_2\in C(\overline\Omega)$ and smooth $\partial\Omega$, the
conclusion follows
directly from Theorem~\ref{thm:boundary}\textup{(a)} with $U=\Hn$.
Indeed, the potentials
agree on $\partial\Omega$, and each interior point has the same
potential value as an
endpoint of its vertical fibre component because the potentials are
independent of $t$.
For general $q_1,q_2\in L^\infty(\Omega)$, the proof for $n\ge2$ uses
the complex
geometrical optics solutions of Sylvester and Uhlmann~\cite{SU87} in $\R^{2n}$.
For $n=1$ it uses the two-dimensional method of Bl\aa sten, Imanuvilov and
Yamamoto~\cite{BIY15} in the form of Proposition~\ref{prop:BIY}, with
the vertical
fibre length as a weight. On a smooth domain, Theorem~\ref{thm:fibre-monotone}
allows the second potential to vary monotonically along each vertical
fibre component.

\begin{theorem}\label{thm:fibre-monotone}
  Let $\Omega\subset\Hn$ be a bounded domain with smooth boundary and let
  $q_1,q_2\in L^\infty(\Omega)$ be real, with zero outside the
  Dirichlet spectrum
  of each $-\cL+q_j$. Suppose $q_1(x,y,t)=Q(x,y)$ a.e. and, for
  almost every $(x,y)$,
  $q_2(x,y,\cdot)$ has a monotone representative on each component of
  $\{t:(x,y,t)\in\Omega\}$. The direction of monotonicity may depend on
  the component.
  If $\DNpot_{q_1}=\DNpot_{q_2}$, then $q_1=q_2$.
\end{theorem}

The proof recovers the
interior limits of both potentials at the endpoints of almost every
fibre component.
Taking $q_2$ independent of $t$ as well gives a proof of
Theorem~\ref{thm:tindep} for smooth $\partial\Omega$ without complex
geometrical optics solutions; these are needed only when
$\partial\Omega$ is not smooth.

\begin{theorem}[ordered potentials]\label{thm:ordered}
  Let $q_1,q_2\in L^\infty(\Omega)$ with $q_1\le q_2$ a.e., and
  assume that $-\cL+q_1$ is positive
  definite on $\Sob_0(\Omega)$ \textup{(}e.g.\ $q_1\ge0$\textup{)}.
  \begin{enumerate}[label=\textup{(\alph*)}]
    \item If $\langle(\DNpot_{q_2}-\DNpot_{q_1})1,1\rangle=0$, then $q_1=q_2$.
    \item If $0\le q_1\le q_2\le M$ a.e., let
      $D=\{(x,y):(x,y,t)\in\Omega\text{ for some }t\}$ and let $W$ be
      the minimum width of $D$, namely
      \[
        W=\min_{e\in S^{2n-1}}\left(\sup_{z\in D}e\cdot z-\inf_{z\in
        D}e\cdot z\right),
        \qquad z=(x,y)\in\R^{2n}.
      \]
      Then
      \begin{equation}\label{eq:stability}
        \frac{\|q_2-q_1\|_{L^1(\Omega)}}{\cosh^2(\sqrt M\,W/2)}
        \;\le\;\big\langle(\DNpot_{q_2}-\DNpot_{q_1})1,1\big\rangle
        \;\le\;\|q_2-q_1\|_{L^1(\Omega)} .
      \end{equation}
  \end{enumerate}
\end{theorem}

For a real conductivity $\gamma\in L^\infty(\Omega)$ with $\gamma\ge
c_0>0$, let $\DNcond_\gamma$ be the
weakly defined DN map of the conductivity equation
$\operatorname{div}_H(\gamma\nH u)=\sum_jV_j(\gamma V_ju)=0$
(Section~\ref{sec:conductivity}).

\begin{theorem}[conductivity equation]\label{thm:conductivity}
  Let $\gamma_1,\gamma_2\in L^\infty(\Omega)$ be real-valued with
  $\gamma_j\ge c_0>0$.
  \begin{enumerate}[label=\textup{(\alph*)}]
    \item The derivative of $\gamma\mapsto\DNcond_\gamma$ at
      $\gamma\equiv1$ is injective on $L^\infty(\Omega)$.
    \item Let $\partial\Omega$ be smooth,
      $\DNcond_{\gamma_1}=\DNcond_{\gamma_2}$, and $U\subset\Hn$ be open.
      If $\gamma_1,\gamma_2$ are smooth up to the boundary on
      $U\cap\overline\Omega$, then all derivatives of
      $\gamma_1-\gamma_2$ vanish on $U\cap\partial\Omega$. If they
      extend continuously to $U\cap\overline\Omega$, then
      $\gamma_1=\gamma_2$ on $U\cap\partial\Omega$.
    \item Let $\partial\Omega$ be smooth, $\gamma_1,\gamma_2\in
      C^\infty(\overline\Omega)$, and
      $\DNcond_{\gamma_1}=\DNcond_{\gamma_2}$. Suppose there is
      $e\in\R^{2n+1}\setminus\{0\}$ such that on every
      component $I$ of the intersection of $\Omega$ with a line
      parallel to $e$, the difference
      $(\gamma_1-\gamma_2)|_I$ extends to a quasianalytic
      Denjoy--Carleman class on an open segment
      containing $\overline I$. Then $\gamma_1=\gamma_2$. This
      includes real-analytic extensions.
    \item Let $\partial\Omega$ be smooth and suppose
      $\gamma_1(x,y,t)=g(x,y)$ almost everywhere in
      $\Omega$. For almost every $(x,y)$, assume $\gamma_2(x,y,\cdot)$ has
      a monotone representative
      on each component of $\{t:(x,y,t)\in\Omega\}$. The direction of
      monotonicity may depend on
      the component. If $\DNcond_{\gamma_1}=\DNcond_{\gamma_2}$, then
      $\gamma_1=\gamma_2$.
  \end{enumerate}
\end{theorem}

Finally, we describe the reduction to
the Schr\"odinger equation, valid
for conductivities
that agree to first order on $\partial\Omega$, although this
reduction is not used in the article.

\begin{theorem}[reduction to the Schr\"odinger equation]\label{thm:reduction}
  Let $\partial\Omega$ be smooth and let $\gamma_1,\gamma_2\in
  C^2(\overline\Omega)$ be positive on $\overline\Omega$.
  Suppose $\gamma_1=\gamma_2$ and $\nabla\gamma_1=\nabla\gamma_2$ on
  $\partial\Omega$, and set
  $q_j=(\cL\sqrt{\gamma_j})/\sqrt{\gamma_j}$ for $j=1,2$.
  If $\DNcond_{\gamma_1}=\DNcond_{\gamma_2}$, then $\DNpot_{q_1}=\DNpot_{q_2}$.
  If moreover $q_1=q_2$, then $\gamma_1=\gamma_2$.
\end{theorem}

\subsection{Discussion}
For general bounded potentials the nonlinear uniqueness question remains open.
For smooth potentials on a smooth domain the boundary jet is
determined, but an interior
difference may be flat at the boundary. Positivity controls an
ordered difference
(Theorem~\ref{thm:ordered}).

\subsection*{Organization}
Section~\ref{sec:prelim} collects preliminaries.
Theorem~\ref{thm:linear} is proved in Section~\ref{sec:linear},
Theorems~\ref{thm:boundary} and~\ref{thm:quasianalytic} in
Section~\ref{sec:boundary}, Theorem~\ref{thm:tindep} in
Section~\ref{sec:tindep}, Theorem~\ref{thm:fibre-monotone} in
Section~\ref{sec:fibre-monotone},
Theorem~\ref{thm:ordered} in Section~\ref{sec:ordered}, and
Theorems~\ref{thm:conductivity} and~\ref{thm:reduction} in
Section~\ref{sec:conductivity}.

\section{Preliminaries}\label{sec:prelim}

\subsection{The Heisenberg group}
The group law on $\Hn=\R^n_x\times\R^n_y\times\R_t$ is
$(x,y,t)\cdot(x',y',t')=(x+x',y+y',t+t'+2(y\cdot x'-x\cdot y'))$; the
fields \eqref{eq:frame}
are left-invariant, Lebesgue measure is the Haar measure, and
\[
  [X_j,Y_j]=-4\partial_t,
\]
all other brackets of the $X_j,Y_k$ vanishing. We write $V_1,\dots,V_{2n}$ for
$X_1,\dots,X_n,Y_1,\dots,Y_n$ and $\nH u=(V_1u,\dots,V_{2n}u)$. The
horizontal distribution
is $H=\ker\theta$, $\theta=\dd t+2\sum_j(x_j\dd y_j-y_j\dd x_j)$, and
$\dd\theta=4\sum_j\dd x_j\wedge\dd y_j$
is non-degenerate on $H$. We will also identify $(x,y)$ with $z=x+iy\in\C^n$.

\subsection{Horizontal Sobolev spaces}
For an open set $\Omega\subset\Hn$, we define the following
horizontal Sobolev spaces:
\begin{itemize}
  \item $\Sob(\Omega)=\{u\in L^2(\Omega):\nH u\in L^2(\Omega;\R^{2n})\}$,
    where $\nH u$ is the distributional horizontal gradient, with norm
    \[
      \|u\|_{\Sob}=\bigl(\|u\|_{L^2}^2+\|\nH u\|_{L^2}^2\bigr)^{1/2}.
    \]
  \item $\Sob_0(\Omega)$, the closure of $C_0^\infty(\Omega)$ in $\Sob(\Omega)$.
  \item $S^{-1,2}(\Omega)=\bigl(\Sob_0(\Omega)\bigr)^*$, the continuous dual of
    $\Sob_0(\Omega)$.
  \item $\cT=\Sob(\Omega)/\Sob_0(\Omega)$, the quotient trace space endowed with
    the quotient norm
    \[
      \|[g]\|_{\cT}=\inf_{w\in\Sob_0(\Omega)}\|g+w\|_{\Sob(\Omega)}.
    \]
\end{itemize}
The trace map sends $g\in\Sob(\Omega)$ to its class $[g]$. Thus $g$ and $h$
represent the same boundary data precisely when $g-h\in\Sob_0(\Omega)$.

We use real spaces for
order, positivity and variational minimization. In integral
identities we extend the
energy forms and DN pairings complex bilinearly. Hilbert-space norms
and adjoints
use the usual Hermitian inner products. Smooth functions are dense in
$\Sob(\Omega)$
\cite[Theorem~1.2.3]{FSSC96}. For real $u\in\Sob(\Omega)$ this gives
$u^\pm\in\Sob(\Omega)$ and
$\nH u^+=\mathbf 1_{\{u>0\}}\nH u$ a.e., as in \cite[Lemma~7.6]{GT}.

\begin{lemma}\label{lem:sobolev}
  Let $\Omega\subset\Hn$ be bounded.
  \begin{enumerate}[label=\textup{(\alph*)}]
    \item $\|u\|_{L^2(\Omega)}\le C_\Omega\|\nH u\|_{L^2(\Omega)}$ for
      $u\in\Sob_0(\Omega)$.
    \item The embedding $\Sob_0(\Omega)\hookrightarrow L^2(\Omega)$ is compact.
    \item If $\varphi\in\Sob_0(\Omega)$ is real and $c\in
      C^1(\overline\Omega)$ is nonnegative, then
      $(c+\varphi)^-\in\Sob_0(\Omega)$.
  \end{enumerate}
\end{lemma}

\begin{proof}
  (a) This is straightforward from the horizontal Poincar\'e
  inequality \cite{Jer86}.

  (b) By H\"ormander's subelliptic estimate \cite{Hor67} (one can
    take $\eps=\frac12$ for $\Hn$
  \cite{FS74}), there are $\eps,C>0$ with
  \[
    \|u\|_{H^\eps(\R^{2n+1})}\le C\big(\|\nH
    u\|_{L^2}+\|u\|_{L^2}\big),\qquad u\in C_0^\infty(\Omega).
  \]
  Hence $\Sob_0(\Omega)$ embeds continuously into the space of $u\in
  H^\eps(\R^{2n+1})$ supported in
  $\overline\Omega$, which embeds compactly into $L^2(\Omega)$ by
  Rellich's theorem.

  (c) Take real $\varphi_k\in C_0^\infty(\Omega)$ converging to
  $\varphi$ in $\Sob(\Omega)$.
  Since $c\ge0$, $(c+\varphi_k)^-$ is locally Lipschitz and compactly
  supported in $\Omega$.
  Interior mollification places it in $\Sob_0(\Omega)$. Its
  horizontal gradient is bounded
  pointwise by $|\nH c|+|\nH\varphi_k|$, so these negative parts are
  bounded in $\Sob(\Omega)$.
  The negative-part map is Lipschitz on $\R$, giving convergence in
  $L^2$ to $(c+\varphi)^-$.
  A weakly convergent subsequence in $\Sob(\Omega)$ has the same
  limit, which belongs to the
  closed subspace $\Sob_0(\Omega)$.
\end{proof}

\subsection{The Dirichlet problem and the DN map}
Let $\Omega$ be bounded and $q\in L^\infty(\Omega)$. Put
\[
  B_q(u,v)=\int_\Omega\big(\nH u\cdot\nH v+q\,uv\big)\dd x,\qquad
  u,v\in\Sob(\Omega).
\]

Define $A_q:\Sob_0(\Omega)\to S^{-1,2}(\Omega)$ by $A_qu=(-\cL+q)u$
in the distributional sense. Thus, for every $u,\varphi\in\Sob_0(\Omega)$,
\[
  \langle A_qu,\varphi\rangle
  =\int_\Omega\bigl(\nH u\cdot\nH\varphi+q\,u\varphi\bigr)\dd x
  =B_q(u,\varphi).
\]

\begin{definition}\label{def:eigen}
  We say that \emph{$0$ is not a Dirichlet eigenvalue} of $-\cL+q$ if
  $A_q u=0$ for $u\in \Sob_0(\Omega)$ implies $u=0$. In other words if
  $B_q(u,\varphi)=0$ for $u\in\Sob_0(\Omega)$ and all
  $\varphi\in\Sob_0(\Omega)$ implies $u=0$.
  We say that $-\cL+q$ is \emph{positive
  definite} if $B_q(\varphi,\varphi)>0$ for all $0\ne\varphi\in\Sob_0(\Omega)$.
\end{definition}

The following proposition is standard for elliptic equations. For
completeness, we give a proof for the Heisenberg sub-Laplacian.

\begin{proposition}[weak Dirichlet problem]\label{prop:weak-dirichlet}
  Let $\Omega\subset\Hn$ be bounded and let $q\in L^\infty(\Omega)$ be real.
  \begin{enumerate}[label=\textup{(\alph*)}]
    \item $A_q$ is Fredholm of index zero. It has a bounded inverse
      $G_q:S^{-1,2}(\Omega)\to \Sob_0(\Omega)$
      if and only if $0$ is not a Dirichlet eigenvalue of $-\cL+q$.
      In this case, for every $f\in S^{-1,2}(\Omega)$, $u=G_qf$ is
      the unique weak
      solution of $-\cL u+qu=f$ in $\Omega$ with homogeneous Dirichlet boundary
      condition $[u]=0$. Equivalently, $u\in\Sob_0(\Omega)$ and
      $B_q(u,\varphi)=\langle f,\varphi\rangle$ for every
      $\varphi\in\Sob_0(\Omega)$.
    \item Under the same eigenvalue condition, for every $[g]\in\cT$ there is a
      unique weak solution $u_g\in\Sob(\Omega)$ of the Dirichlet problem
      $-\cL u+qu=0$ in $\Omega$ with boundary data $[u_g]=[g]$.
      Equivalently, $u_g-g\in\Sob_0(\Omega)$ and $B_q(u_g,\varphi)=0$ for every
      $\varphi\in\Sob_0(\Omega)$.
      The map $[g]\mapsto u_g$ from $\cT$ to $\Sob(\Omega)$ is
      bounded and linear.
    \item If $-\cL+q$ is positive definite, then there is a $c>0$ such that
      $B_q(v,v)\ge c\|v\|_{\Sob}^2$ for all $v\in \Sob_0(\Omega)$. In
      particular, $0$ is not a
      Dirichlet eigenvalue. Every $q\ge0$ satisfies this coercivity estimate.
  \end{enumerate}
\end{proposition}

\begin{proof}
  \textup{(a)} Define $J:\Sob_0(\Omega)\to S^{-1,2}(\Omega)$ by
  $\langle Ju,\varphi\rangle=\int_\Omega u\varphi\,\dd x$. For
  $\lambda=\|q\|_\infty+1$ we have $q+\lambda\ge1$, so
  \[
    \langle(A_q+\lambda J)u,u\rangle
    =\|\nH u\|_{L^2}^2+\int_\Omega(q+\lambda)u^2\,\dd x
    \ge\|u\|_{\Sob}^2 .
  \]
  The shifted form is bounded and coercive, so $A_q+\lambda J$ is an isomorphism
  by the Lax--Milgram theorem. The operator $J$ is compact because it factors
  through the compact embedding $\Sob_0(\Omega)\hookrightarrow L^2(\Omega)$ of
  Lemma~\ref{lem:sobolev}(b) and the bounded map $L^2(\Omega)\to
  S^{-1,2}(\Omega)$ given by
  integration against test functions. Thus $A_q$ is a compact
  perturbation of an isomorphism, and so
  Fredholm of index zero. Its range is closed and has codimension
  $\dim\ker A_q$.
  By Definition~\ref{def:eigen}, $0$ is not a Dirichlet eigenvalue exactly when
  $\ker A_q=\{0\}$. In this case $A_q$ maps $\Sob_0(\Omega)$ onto
  $S^{-1,2}(\Omega)$ and has a
  bounded inverse $G_q=A_q^{-1}$.

  \textup{(b)} For boundary data represented by $g\in\Sob(\Omega)$,
  write $u=g+w$ with
  $w\in \Sob_0(\Omega)$. The weak equation $B_q(u,\varphi)=0$ for all
  $\varphi\in \Sob_0(\Omega)$ becomes
  $A_qw=-A'_qg$, where $\langle A'_qg,\varphi\rangle=B_q(g,\varphi)$.
  Hence $w=-G_qA'_qg$ and $u_g=g-G_qA'_qg$ is the unique solution with these
  data. If $g$ is replaced by $g+\eta$ with $\eta\in \Sob_0(\Omega)$, then
  $A'_q(g+\eta)=A'_qg+A_q\eta$, so the correction $w$ changes to $w-\eta$.
  The formula for $u_g$ therefore defines a linear map on $\cT$.
  Since $B_q$ is bounded, $A'_q:\Sob(\Omega)\to S^{-1,2}(\Omega)$ is
  bounded as well.
  Hence $\|u_g\|_{\Sob}\le (1+\|G_q\|\,\|A'_q\|)\|g\|_{\Sob}$. Taking the
  infimum over all representatives of $[g]$ gives the bound in the
  quotient norm.

  \textup{(c)} Suppose $-\cL+q$ is positive definite. If the
  coercivity estimate failed,
  there would be $v_j\in \Sob_0(\Omega)$ with $\|v_j\|_{\Sob}=1$ and
  $B_q(v_j,v_j)\to0$.
  After passing to a subsequence, $v_j\rightharpoonup v$ in
  $\Sob_0(\Omega)$ and $v_j\to v$
  in $L^2(\Omega)$ by Lemma~\ref{lem:sobolev}(b). Consequently
  $\int_\Omega qv_j^2\,\dd x\to\int_\Omega qv^2\,\dd x$, and weak lower
  semicontinuity of $\|\nH v\|_{L^2}^2$ gives $B_q(v,v)\le0$.
  Positive definiteness forces $v=0$. The shifted estimate above now gives
  $1\le B_q(v_j,v_j)+\lambda\|v_j\|_{L^2}^2\to0$, a contradiction.
  In particular the kernel is trivial. For $q\ge0$ coercivity follows directly
  from $B_q(v,v)\ge\|\nH v\|_{L^2}^2$ and the Poincar\'e inequality in
  Lemma~\ref{lem:sobolev}(a).
\end{proof}

We call $u\in\Sob(\Omega)$ a \emph{solution} of $(-\cL+q)u=0$ if
$B_q(u,\varphi)=0$ for all
$\varphi\in C_0^\infty(\Omega)$. By density and continuity of $B_q$, the same
identity then holds for every $\varphi\in \Sob_0(\Omega)$. When $0$
is not a Dirichlet
eigenvalue, each solution is the unique solution for its own boundary class.

\begin{definition}
  If $0$ is not a Dirichlet eigenvalue, the DN map $\DNpot_q:\cT\to\cT^*$ is
  $\langle\DNpot_qg,h\rangle=B_q(u_g,h)$, $g,h\in\Sob(\Omega)$.
\end{definition}

The right-hand side depends only on the class of $h$, because
$B_q(u_g,\cdot)$ vanishes on
$\Sob_0(\Omega)$. Choosing $h=u_h$ gives
$\langle\DNpot_qg,h\rangle=B_q(u_g,u_h)$, so $\DNpot_q$ is
symmetric. When $\partial\Omega$ and the data are smooth and
$x\in\Gamma$, Green's formula identifies
$\DNpot_qg$ near $x$ with $\nH u_g\cdot N_H$, but we never use this.

\begin{lemma}[Alessandrini identity \cite{Ale88}]\label{lem:alessandrini}
  Let $0$ not be a Dirichlet eigenvalue of $-\cL+q_j$, $j=1,2$. For
  $g,h\in\Sob(\Omega)$ let $u_1$ be
  the solution for $q_1$ with data $g$, and $u_2$ the solution for
  $q_2$ with data $h$. Then
  \[
    \langle(\DNpot_{q_1}-\DNpot_{q_2})g,h\rangle=\int_\Omega(q_1-q_2)\,u_1u_2\dd
    x .
  \]
  In particular, if $\DNpot_{q_1}=\DNpot_{q_2}$, then
  $\int_\Omega(q_1-q_2)u_1u_2\dd x=0$ for all solutions
  $u_j\in\Sob(\Omega)$ of $(-\cL+q_j)u_j=0$.
\end{lemma}

\begin{proof}
  $\langle\DNpot_{q_1}g,h\rangle=B_{q_1}(u_1,u_2)$ and, by symmetry,
  $\langle\DNpot_{q_2}g,h\rangle=\langle\DNpot_{q_2}h,g\rangle=B_{q_2}(u_2,u_1)$.
\end{proof}

\begin{lemma}\label{lem:analytic}
  The map $q\mapsto\DNpot_q$ is real-analytic from a neighbourhood of
  $0$ in $L^\infty(\Omega)$ into the
  bounded operators $\cT\to\cT^*$, and its derivative at $0$ is given by
  $\langle d\DNpot_0[f]g,h\rangle=\int_\Omega f\,u^0_gu^0_h\dd x$,
  where $u^0_g$ denotes the $\cL$-harmonic
  extension of $g$.
\end{lemma}

\begin{proof}
  Let $E:\cT\to\Sob(\Omega)$, $Eg=u^0_g$, be the bounded harmonic extension
  operator from Proposition~\ref{prop:weak-dirichlet}\textup{(b)}
  with $q=0$, and let
  $M_q:\Sob(\Omega)\to S^{-1,2}(\Omega)$, $\langle
  M_qu,\varphi\rangle=\int_\Omega qu\varphi$, so that
  $\|M_q\|\le\|q\|_\infty$. If $u=u^q_g$, then
  $u-Eg\in\Sob_0(\Omega)$ and $A_0(u-Eg)=-M_qu$, i.e.\
  $(I+G_0M_q)u=Eg$. For $\|q\|_\infty<\|G_0\|^{-1}$ the Neumann
  series shows that
  $q\mapsto u^q_g=(I+G_0M_q)^{-1}Eg$ is analytic, uniformly for
  $\|g\|_\cT\le1$, and hence so is
  $\langle\DNpot_qg,h\rangle=B_q(u^q_g,Eh)$. Differentiating at $q=0$ gives
  $\int fEg\,Eh+B_0(\dot u,Eh)$ with $\dot u\in\Sob_0(\Omega)$, and
  $B_0(\dot u,Eh)=0$ since $Eh$ is a
  solution.
\end{proof}

\subsection{Characteristic points and a Hardy inequality}
Let $\partial\Omega$ be smooth with defining function $\rho$,
i.e.\ $\rho\in C^\infty(\Hn)$, $\Omega=\{\rho>0\}$
near $\partial\Omega$, $\dd\rho\neq0$ on $\partial\Omega$. The set
$\Gamma=\{x\in\partial\Omega:\nH\rho(x)\neq0\}$ does not depend on
the choice of $\rho$.

\begin{lemma}[{\cite[Th\'eor\`eme~1]{Der72}}]\label{lem:Gamma}
  $\Gamma$ is open and dense in $\partial\Omega$.
\end{lemma}

This is a special case of a theorem of Derridj: for any system of
$C^\infty$ vector
fields satisfying H\"ormander's condition near $\overline\Omega$, the
set of points of $\partial\Omega$ at which all
the fields are tangent to $\partial\Omega$ is a closed set of surface
measure zero. Sharper estimates on
the size of the characteristic set of hypersurfaces in $\Hn$ are due
to Balogh \cite{Bal03}. We
include the short proof of the statement we need.

\begin{proof}
  Openness is clear. A point $x\in\partial\Omega\setminus\Gamma$
  satisfies $T_x\partial\Omega=H_x$. If $\partial\Omega\setminus\Gamma$
  contained a relatively open set $W\neq\varnothing$, then $W$ would
  be a $2n$-dimensional integral manifold
  of $H$, so $\theta|_W=0$ and $\dd\theta|_W=0$. Then each $T_xW=H_x$
  would be isotropic for the
  symplectic form $\dd\theta|_{H_x}$, which is impossible since
  isotropic subspaces of a
  $2n$-dimensional symplectic space have dimension at most $n$.
\end{proof}

\begin{lemma}[Hardy inequality]\label{lem:hardy}
  Let $x_0\in\Gamma$. There are $r,C>0$ such that
  \[
    \int_{\Omega\cap B(x_0,r)}\frac{|\varphi|^2}{\rho^{2}}\dd x\le
    C\|\varphi\|_{\Sob(\Omega)}^2\qquad\text{for all }\varphi\in\Sob_0(\Omega).
  \]
\end{lemma}

Lemma~\ref{lem:hardy} is a local, non-sharp form of known global
Hardy inequalities with
distance to the boundary. For convex $\Omega\subset\Hn$, Larson
\cite[Theorem~3.1]{Lar16} proved
\[
  \int_\Omega|\nH u|^2\dd
  x\ge\frac14\int_\Omega\frac{|\nu_H|^2}{\operatorname{dist}(x,\partial\Omega)^2}\,|u|^2\dd
  x,\qquad u\in C_0^\infty(\Omega),
\]
where $\operatorname{dist}$ is the Euclidean distance, $\nu$ is the
unit normal at a nearest boundary point
and $|\nu_H|^2=\sum_j\langle V_j,\nu\rangle^2$; see also \cite{RSS20}
for half-spaces and
\cite{BCT26} for further geometric conditions. On $\partial\Omega$
one has $|\nu_H|=|\nH\rho|/|\nabla\rho|$, which
vanishes exactly at characteristic points; this is why
Lemma~\ref{lem:hardy} is restricted to
neighbourhoods of points of $\Gamma$, and for convex $\Omega$ it
follows from Larson's inequality. For
general bounded domains whose complement is uniformly $(X,2)$-fat,
Danielli, Garofalo and
Phuc \cite{DGP09} proved $\int_\Omega|u|^2\delta^{-2}\le
C\int_\Omega|\nH u|^2$, with $\delta$ the
Carnot--Carath\'eodory distance to $\partial\Omega$. Since $\delta\le
C\rho$ near points of $\Gamma$ (follow the
integral curve of $-\nH\rho/|\nH\rho|$ to $\partial\Omega$), this
also gives Lemma~\ref{lem:hardy} for such
domains. The local statement needs no assumption on $\Omega$ beyond
smoothness, and its proof is
the classical one-dimensional argument along a horizontal field
transversal to $\partial\Omega$.

\begin{proof}
  Let $W=\sum_j(V_j\rho)V_j$, a horizontal field with
  $W\rho=|\nH\rho|^2>0$ near $x_0$. Take
  flow-box coordinates $(\sigma,\eta)\in(-a,a)\times B'$,
  $B'\subset\R^{2n}$, on a neighbourhood $\mathcal N$
  of $x_0$, in which $W=\partial_\sigma$; the Jacobian is bounded
  above and below. Since $\partial_\sigma\rho>0$, after
  shrinking $\mathcal N$ we have $\Omega\cap\mathcal
  N=\{\sigma>\beta(\eta)\}$ for a smooth $\beta$, and
  $\rho\ge c(\sigma-\beta(\eta))$ there. Let $\chi\in
  C_0^\infty(\mathcal N)$ equal $1$ on $B(x_0,r)$. For
  $\varphi\in C_0^\infty(\Omega)$ the function $g=\chi\varphi$
  vanishes for $\sigma\le\beta(\eta)$ and near $\sigma=\pm a$, so
  the one-dimensional Hardy inequality
  $\int_{\beta}^{a}|g|^2(\sigma-\beta)^{-2}\dd\sigma\le4\int_\beta^a|\partial_\sigma
  g|^2\dd\sigma$, integrated in $\eta$, gives
  $\int_{\Omega\cap B(x_0,r)}|\varphi|^2\rho^{-2}\le
  C\|W(\chi\varphi)\|_{L^2}^2\le C'\|\varphi\|_{\Sob}^2$, because
  $|Wu|\le|\nH\rho||\nH u|$. The general case follows by density and
  Fatou's lemma.
\end{proof}

\section{The linearized problem}\label{sec:linear}

\begin{lemma}\label{lem:identities}
  Let $R=\sum_j(y_j\partial_{x_j}-x_j\partial_{y_j})$. Then
  \[
    \cL=\Delta_{x,y}+4\,\partial_tR+4|z|^2\partial_t^2. \label{eq:Lsplit}
  \]
\end{lemma}

\begin{proof}
  Since $X_j$ does not differentiate $y_j$ and $Y_j$
  does not differentiate $x_j$,
  \[
    X_j^2u=X_j(u_{x_j}+2y_ju_t)=u_{x_jx_j}+4y_ju_{x_jt}+4y_j^2u_{tt},
  \]
  \[
    Y_j^2u=Y_j(u_{y_j}-2x_ju_t)=u_{y_jy_j}-4x_ju_{y_jt}+4x_j^2u_{tt}.
  \]
  Summing over $j$ gives $\cL
  u=\Delta_{x,y}u+4\partial_t\sum_j(y_ju_{x_j}-x_ju_{y_j})+4|z|^2u_{tt}$,
  which is
  \eqref{eq:Lsplit}.
\end{proof}

\begin{lemma}\label{lem:Lonto}
  For every polynomial $g$ on $\Hn$ there is a polynomial $p$ with $\cL p=g$ and
  $\deg_tp\le\deg_tg$.
\end{lemma}

\begin{proof}
  In \eqref{eq:Lsplit} the last two terms lower the degree in $t$.
  Write $g=g_m(z)t^m+g'$
  with $\deg_tg'<m$, and choose a polynomial $p_m(z)$ with
  $\Delta_{x,y}p_m=g_m$ (the Laplacian maps
  polynomials onto polynomials). Then $g-\cL(p_mt^m)$ has degree $<m$
  in $t$; induct on $m$.
\end{proof}

\begin{lemma}[{\cite{Sch90}}]\label{lem:harmonicproducts}
  On $\R^N$, $N\ge2$, every polynomial is a finite sum $\sum_ia_ib_i$
  with $a_i,b_i$ harmonic
  polynomials.
\end{lemma}

This is a theorem of Schonbek; we include a short proof for completeness.

\begin{proof}
  Let $\eta\in\C^N$, with the bilinear product $\eta\cdot\eta$. If
  $\eta\cdot\eta=0$ put $v=0$. Otherwise the
  bilinear form is non-degenerate on $\eta^\perp=\{v:\eta\cdot
  v=0\}$, which has dimension $N-1\ge1$, so
  $v\cdot v$ takes all complex values on $\eta^\perp$; choose
  $v\in\eta^\perp$ with $v\cdot v=-\eta\cdot\eta$. In both
  cases $\zeta_\pm=(\eta\pm v)/2$ satisfy $\zeta_\pm\cdot\zeta_\pm=0$
  and $\zeta_++\zeta_-=\eta$, so
  $(\eta\cdot z)^d=\sum_k\binom dk(\zeta_+\cdot z)^k(\zeta_-\cdot
  z)^{d-k}$, and $(\zeta_\pm\cdot z)^k$ are harmonic. The
  powers $(\eta\cdot z)^d$ span the homogeneous polynomials of degree
  $d$. Taking real parts of the resulting
  identities gives the assertion for real polynomials as well.
\end{proof}

\begin{proof}[Proof of Theorem~\ref{thm:linear}]
  Let $\mathcal P$ be the linear span of products of two
  $\cL$-harmonic polynomials. We show by
  induction on $k$ that $m(z)t^k\in\mathcal P$ for every polynomial
  $m$ on $\R^{2n}$. Write
  $m=\sum_ia_ib_i$ by Lemma~\ref{lem:harmonicproducts}. For $k=0$
  note that harmonic functions of
  $z$ alone are $\cL$-harmonic. For $k\ge1$, by \eqref{eq:Lsplit} and
  $\Delta a_i=0$, $\cL(a_it^k)$ has
  degree $<k$ in $t$, and Lemma~\ref{lem:Lonto} gives $p_i$ with
  $\deg_tp_i<k$ and
  $\cL p_i=\cL(a_it^k)$. Then $h_i=a_it^k-p_i$ is $\cL$-harmonic and
  $\sum_ih_ib_i=mt^k-\sum_ip_ib_i$, where the last sum lies in
  $\mathcal P$ by the induction hypothesis.
  Hence $\mathcal P$ is the space of all polynomials, which is dense
  in $C(\overline\Omega)$, and $f=0$.

  The polynomials are solutions in $\Sob(\Omega)$, so if
  $d\DNpot_0[f]=0$ then $\int fu_1u_2=0$ for all
  $\cL$-harmonic polynomials by Lemma~\ref{lem:analytic}, and $f=0$.
\end{proof}

\begin{corollary}\label{cor:finitedim}
  Let $Y\subset L^\infty(\Omega)$ be a finite-dimensional subspace.
  There are $\delta,c>0$ such that
  $\|\DNpot_{q_1}-\DNpot_{q_2}\|_{\cT\to\cT^*}\ge
  c\|q_1-q_2\|_{L^\infty}$ for all $q_1,q_2\in Y$ with
  $\|q_j\|_{L^\infty}<\delta$.
\end{corollary}

\begin{proof}
  $F(q)=\DNpot_q$ is $C^1$ near $0$ (Lemma~\ref{lem:analytic}), and
  $F'(0)|_Y$ is injective, so
  $\|F'(0)y\|\ge2c\|y\|$ on $Y$. For $\delta$ small,
  $\|F'(q)-F'(0)\|\le c$ when $\|q\|<\delta$, and
  $F(q_1)-F(q_2)=\int_0^1F'(q_2+\tau(q_1-q_2))\dd\tau\,(q_1-q_2)$.
\end{proof}

\section{Boundary determination and quasianalytic
potentials}\label{sec:boundary}

Kohn and Vogelius~\cite{KV84} proved that the Euclidean conductivity
DN map determines
all derivatives of a smooth conductivity at the boundary. Sylvester
and Uhlmann~\cite{SU88}
obtained boundary stability estimates from the symbol of the DN map.
Salo~\cite[\S4.1 of the preprint]{Sal24} gives a proof using a complex phase.
His Proposition~4.7 constructs approximate solutions concentrating
near the boundary, and his
proof of Theorem~4.3 uses the corrected solutions in an integral
identity to recover
successive normal derivatives.

We adapt this construction to the Heisenberg sub-Laplacian. We first
assume that the identity
$0$ is a non-characteristic point of the smooth boundary
$\partial\Omega$.  Near it we construct WKB approximate solutions
with a complex polynomial phase.
The condition $\nH\rho(0)\ne0$ allows us to
choose a complex linear phase whose horizontal gradient satisfies the eikonal
equation at $0$. In Lemma~\ref{lem:phase} we extend it to a polynomial $\Phi$
solving $\sum_j(V_j\Phi)^2=0$ to arbitrarily high finite order there. The
freedom in the tangential Hessian gives $-\Re\Phi(v)\ge\tfrac12\rho(v)+c|v|^2$,
so $e^{\Phi/h}$ concentrates on the scale $h$ in the normal direction and
$\sqrt h$ in tangential directions. Lemma~\ref{lem:transport} constructs the
amplitudes, and Lemma~\ref{lem:integrals} estimates the resulting integrals.
While proving Theorem~\ref{thm:boundary}\textup{(a)}, we use the local
Hardy inequality of Lemma~\ref{lem:hardy} to control the remainder, in the
spirit of Brown's paper~\cite{Bro01}. Finally, left
translation gives the construction at every non-characteristic boundary point.

For a complex function $\Phi$ we write
$(\nH\Phi)^2=\sum_j(V_j\Phi)^2$ (no complex conjugation) and
$\cV_\Phi=\sum_j(V_j\Phi)V_j$. For $h>0$,
$V_j(e^{\Phi/h}a)=e^{\Phi/h}(h^{-1}aV_j\Phi+V_ja)$, and applying
$V_j$ once more,
\[
  V_j^2(e^{\Phi/h}a)=e^{\Phi/h}\Big[h^{-2}a(V_j\Phi)^2+h^{-1}\big(2V_j\Phi\,V_ja+aV_j^2\Phi\big)+V_j^2a\Big].
\]
Summing over $j$ gives
\begin{equation}\label{eq:conj}
  \cL(e^{\Phi/h}a)=e^{\Phi/h}\Big[h^{-2}(\nH\Phi)^2a+h^{-1}\big(2\cV_\Phi
  a+(\cL\Phi)a\big)+\cL a\Big].
\end{equation}

\begin{lemma}[phase]\label{lem:phase}
  For every $M\in\N$ there are a complex polynomial $\Phi$ and
  constants $\delta,c,C>0$ such that
  \begin{enumerate}[label=\textup{(\roman*)}]
    \item $\Phi(0)=0$ and $\cV_\Phi(0)\neq0$;
    \item $|(\nH\Phi)^2(v)|\le C|v|^M$ for $|v|<\delta$;
    \item $\tfrac12\rho(v)+c|v|^2\le-\Re\Phi(v)\le C(\rho(v)+|v|^2)$
      for $v\in\overline\Omega$, $|v|<\delta$.
  \end{enumerate}
  The polynomial $\bar\Phi$ has the same properties.
\end{lemma}

\begin{proof}
  Put $D_j=V_j(0)$. By~\eqref{eq:frame}, $D_j=\partial_{x_j}$ and
  $D_{n+j}=\partial_{y_j}$ for $1\le j\le n$. Thus $r:=\nH\rho(0)$ is the
  Euclidean gradient in $(x,y)$ at $0$. Since the origin is
  non-characteristic, $r\ne0$.
  Choose $s\in\R^{2n}$ perpendicular to $r$ with $|s|=|r|$ and set
  \[
    \Phi_1(v)=-\dd\rho(0)v+i\,s\cdot(x,y),\qquad v=(x,y,t).
  \]
  Writing $p_j=\dd\Phi_1(D_j)=-r_j+is_j$, we obtain
  \[
    \sum_j p_j^2=|r|^2-|s|^2-2i\,r\cdot s=0.
  \]
  Thus the constant term of the eikonal equation vanishes. Put
  $C_0=\sum_j p_jD_j$ and $T=\ker\dd\rho(0)=T_0\partial\Omega$.
  Then $\dd\rho(0)(\Re C_0)=-|r|^2$, whereas $\dd\rho(0)(\Im C_0)=r\cdot s=0$.
  In particular $\Re C_0$ is transverse to $T$, and $\Im C_0$ is a
  nonzero vector in $T$.

  We next choose the quadratic part of $\Phi$ to cancel the linear eikonal error
  and to give decay along the boundary. Write $V_j(v)=D_j+L_j(v)$.
  By~\eqref{eq:frame}, $L_j(v)=2y_j\partial_t$ and
  $L_{n+j}(v)=-2x_j\partial_t$ for $1\le j\le n$.
  For a complex symmetric bilinear form $H$, set
  $\Phi_2(v)=\tfrac12 H(v,v)$. Then
  \[
    V_j(\Phi_1+\Phi_2)
    =p_j+\dd\Phi_1(L_j(v))+H(D_j,v)+O(|v|^2).
  \]
  After squaring and summing, the linear term vanishes precisely when
  \[
    H(C_0,v)=\ell(v),\qquad
    \ell(v)=-\sum_j p_j\,\dd\Phi_1(L_j(v)).
  \]
  This equation leaves the restriction of $H$ to $T\times T$ free. Indeed, take
  $e_0=\Re C_0$, $e_1=\Im C_0$ and complete $e_1$ to a basis
  $e_1,\ldots,e_{2n}$ of $T$. Write $H_{ab}=H(e_a,e_b)$. After choosing all
  $H_{ab}$ with $a,b\ge1$, set
  \[
    H_{0a}=H_{a0}=\ell(e_a)-iH_{1a}\quad(1\le a\le 2n),
    \qquad H_{00}=\ell(e_0)-iH_{10}.
  \]
  These choices give $H(e_0+ie_1,e_a)=\ell(e_a)$ for every $a$, as required.
  For tangent vectors $u,w$ choose
  \[
    H(u,w)=-\Hess\rho(0)(u,w)-2\langle u,w\rangle ,
  \]
  where the inner product is Euclidean. With this choice the quadratic Taylor
  term of $\Re(\Phi_1+\Phi_2)+\rho$ on $T$ is exactly $-|v|^2$ for $v\in T$.

  We first establish (iii) for the quadratic phase $Q=\Phi_1+\Phi_2$.
  Put $A(v)=\Re Q(v)+\rho(v)$. Its value and first derivative vanish at $0$,
  and the quadratic term of $A(v)+|v|^2$ vanishes on $T$.
  Choose a fixed $N$ with $\dd\rho(0)N=1$ and write $v=v_T+\alpha N$,
  where $\alpha=\dd\rho(0)v$ and $v_T\in T$. Every surviving quadratic term
  contains a factor $\alpha$, and $|v_T|+|\alpha|\le C|v|$. Taylor's
  formula gives
  \[
    A(v)\le -|v|^2+C|\alpha|\,|v|+C|v|^3 .
  \]
  Since $\rho(v)=\alpha+O(|v|^2)$ and $\rho\ge0$ on $\overline\Omega$,
  we have $|\alpha|\le\rho+C|v|^2$ there. Thus, after increasing $C$,
  \[
    -\Re Q(v)=\rho(v)-A(v)\ge (1-C|v|)\rho(v)+(1-C|v|)|v|^2 .
  \]
  Taking $C\delta\le\tfrac12$ gives $-\Re Q(v)\ge\tfrac12\rho(v)+\tfrac12|v|^2$.
  The upper bound in (iii) follows from $|A(v)|\le C|v|^2$.

  It remains to cancel higher eikonal errors. Put $K=\max\{2,M\}$ and write
  $E(F)=\sum_j(V_jF)^2$. The choice of $H$ gives $E(Q)=O(|v|^2)$.
  For $3\le m\le K$, suppose $F=\Phi_1+\cdots+\Phi_{m-1}$ satisfies
  $E(F)=O(|v|^{m-1})$, and denote its homogeneous term of degree
  $m-1$ by $G_{m-1}$.
  If $P$ is homogeneous of degree $m$, then $V_jF=p_j+O(|v|)$ and
  $V_jP=D_jP+O(|v|^m)$, where $D_jP$ denotes the constant directional
  derivative.
  Expanding $E(F+P)$ gives
  \[
    E(F+P)=G_{m-1}+2C_0P+O(|v|^m).
  \]
  Here $C_0P=\sum_j p_jD_jP$, and the terms $(V_jP)^2$ have degree at least
  $2m-2\ge m$. Since $C_0\ne0$, choose complex linear coordinates in which
  $C_0=\partial_{w_1}$. Integrating $-G_{m-1}/2$ term by term in $w_1$
  gives a homogeneous polynomial $\Phi_m$ of degree $m$ that cancels the
  displayed term. Induction yields $E(\Phi)=O(|v|^K)$ for
  $\Phi=\Phi_1+\cdots+\Phi_K$, proving (ii).

  It remains to check (iii) for the completed phase. Since $\Phi-Q=O(|v|^3)$,
  we may shrink $\delta$ so that $|\Re(\Phi-Q)|\le\tfrac14|v|^2$. Hence
  \[
    \tfrac12\rho(v)+\tfrac14|v|^2\le-\Re\Phi(v)
    \le C'\bigl(\rho(v)+|v|^2\bigr)
    \qquad (v\in\overline\Omega,\ |v|<\delta).
  \]

  Finally, the fields
  $V_j$ are real, so complex conjugation preserves $\Re\Phi$ and conjugates
  both $E(\Phi)$ and $\nH\Phi$. All three assertions therefore also hold for
  $\bar\Phi$.
\end{proof}

\begin{lemma}[transport equations]\label{lem:transport}
  Let $\Phi$ be as in Lemma~\ref{lem:phase}, let $g$ be smooth near
  $0$, $\alpha\in\C$ and
  $M'\in\N$. There is a polynomial $a$ with $a(0)=\alpha$ and
  $(2\cV_\Phi+\cL\Phi)a-g=O(|v|^{M'})$.
\end{lemma}

\begin{proof}
  Write $T_\Phi a=(2\cV_\Phi +\cL\Phi) a$. Let $P$ be
  homogeneous of degree $m+1$. We have
  \[
    \cV_\Phi P=\cV_\Phi(0)P+(\cV_\Phi-\cV_\Phi(0))P.
  \]
  Since the coefficients
  of $\cV_\Phi-\cV_\Phi(0)$ vanish at $0$ and $\cL\Phi$ is bounded
  near $0$, we have
  \[
    T_\Phi P
    =2\cV_\Phi(0)P+O(|v|^{m+1}).
  \]
  Thus the  term of degree $m$ in $T_\Phi(a+P)$ equals that of $T_\Phi a$ plus
  $2\cV_\Phi(0)P$, and their lower Taylor coefficients agree.

  Start with $A_0=\alpha$. Suppose $A_m$ has degree at most $m$,
  $A_m(0)=\alpha$, and $g-T_\Phi A_m=O(|v|^m)$. Let $R_m$ be the
  homogeneous term of degree $m$ in the Taylor expansion of this residual.
  For $m=0$ it is the constant $R_0=g(0)-(\cL\Phi)(0)\alpha$.
  We seek a homogeneous polynomial $P_{m+1}$ satisfying
  $2\cV_\Phi(0)P_{m+1}=R_m$, which is trivial, for $\cV_\Phi(0)$ is a
  parallel (constant-coefficient) vector field.

  Set $A_{m+1}=A_m+P_{m+1}$. Then $g-T_\Phi
  A_{m+1}=R_m+O(|v|^{m+1})$, so the estimate for $T_\Phi P_{m+1}$
  above yields $g-T_\Phi A_{m+1}=O(|v|^{m+1})$. Starting from $A_0$ and
  iterating for $m=0,\ldots,M'-1$ gives $a=A_{M'}$.
\end{proof}

\begin{lemma}\label{lem:integrals}
  Let $\Phi,\delta$ be as in Lemma~\ref{lem:phase} and
  $0<\delta'\le\delta$. For $k,L\ge0$ and
  $0<h\le1$,
  \[
    \int_{\Omega\cap B(0,\delta')}\rho^k|v|^Le^{2\Re\Phi/h}\dd v\le C
    h^{n+1+k+L/2},\qquad
    \int_{\Omega\cap B(0,\delta')}\rho^ke^{2\Re\Phi/h}\dd v\ge c\,h^{n+1+k},
  \]
  with $c,C>0$ independent of $h$ \textup{(}the lower bound for $h\le
  h_0(\delta')$\textup{)}.
\end{lemma}

\begin{proof}
  Let $T=T_0\partial\Omega$, choose $N$ with $\dd\rho(0)N=1$, and let
  $P_T$ project
  onto $T$ along $N$. Near $0$, $y=(\rho(v),P_Tv)\in\R\times T$ gives
  local coordinates. In this chart $\Omega$ corresponds to
  $\{y_0>0\}$, and $|v|\asymp y_0+|y'|$ there. By
  Lemma~\ref{lem:phase}(iii), $e^{2\Re\Phi/h}\le
  e^{-y_0/h-c'|y'|^2/h}$, and the upper bound follows
  from
  \[
    \int_0^\infty\!\!\int_{\R^{2n}}y_0^k(y_0+|y'|)^Le^{-y_0/h-c'|y'|^2/h}\dd
    y'\dd y_0\le C(h^{k+1+L+n}+h^{k+1+n+L/2}).
  \]
  Similarly $e^{2\Re\Phi/h}\ge e^{-C'(y_0+|y'|^2)/h}$ for small $y$,
  which gives the lower bound.
\end{proof}

\begin{proof}[Proof of Theorem~\ref{thm:boundary}]
  Let $f=q_1-q_2$.

  \emph{(a)} Assume $0\in U\cap\Gamma$ and that $q_1,q_2$ extend continuously
  to $U\cap\overline\Omega$. Take $\Phi$ from Lemma~\ref{lem:phase},
  with $M\ge4$.
  Let $B(0,\delta)\subset U$ and the local
  Hardy inequality holds there. Take a real $\chi\in C_0^\infty(B(0,\delta))$
  equal to one on $B(0,\delta/2)$. By Lemma~\ref{lem:transport} there are
  polynomials $a_0,b_0$ with $a_0(0)=b_0(0)=1$ such that
  \[
    T_\Phi a_0=O(|v|^2),\qquad T_{\bar\Phi}b_0=O(|v|^2),
    \qquad T_\Phi=2\cV_\Phi+\cL\Phi .
  \]
  Set $\tilde u_1=\chi e^{\Phi/h}a_0$ and $\tilde u_2=\chi
  e^{\bar\Phi/h}b_0$ and put
  \[
    F_j:=(-\cL+q_j)\tilde u_j,\qquad j=1,2.
  \]

  By the product rule and~\eqref{eq:conj},
  \[
    F_1=\chi e^{\Phi/h}\bigl[-h^{-2}(\nH\Phi)^2 a_0
    -h^{-1}T_\Phi a_0+(-\cL+q_1)a_0\bigr]+R_1,
  \]
  \[
    R_1=-(\cL\chi)(e^{\Phi/h}a_0)-2\nH\chi\cdot\nH (e^{\Phi/h}a_0) .
  \]
  Lemma~\ref{lem:phase}(ii) bounds $|(\nH\Phi)^2|$ by $C|v|^M$, and the
  choice of amplitude gives $|T_\Phi a_0|\le C|v|^2$. Since $a_0$ is
  a polynomial
  and $q_1\in L^\infty(\Omega)$, both $a_0$ and $(-\cL+q_1)a_0$ are bounded on
  $\Omega\cap B(0,\delta)$. On the support of the derivatives of $\chi$ we
  have $|v|\ge\delta/2$, so Lemma~\ref{lem:phase}(iii) gives
  $\Re\Phi\le-c_0$ there for some $c_0>0$. Using
  $\nH (e^{\Phi/h}a_0)=e^{\Phi/h}(\nH a_0+h^{-1}a_0\nH\Phi)$ yields
  $|R_1|\le C(1+h^{-1})e^{-c_0/h}\le C'e^{-c_0/(2h)}$. Thus, almost everywhere
  on $\Omega\cap B(0,\delta)$,
  \[
    |F_1(v)|\le C e^{\Re\Phi(v)/h}
    \bigl(h^{-2}|v|^M+h^{-1}|v|^2+1\bigr)+C'e^{-c_0/(2h)}.
  \]
  By Lemma~\ref{lem:integrals} with $k=2$ and $L=2M$,
  $L=4$, $L=0$,
  \[
    \|\rho F_1\|_{L^2}^2
    \le C h^{n+3}\bigl(h^{M-4}+h^{-2}h^2+1\bigr)+O(e^{-c_0/h}).
  \]
  Here $M\ge4$, so
  $\|\rho F_1\|_{L^2}\le Ch^{1+(n+1)/2}$.
  By Lemma~\ref{lem:hardy} (with $\delta\le r$), for
  $\varphi\in\Sob_0(\Omega)$,
  \[
    \Big|\int_\Omega F_1\varphi\Big|\le\|\rho
    F_1\|_{L^2}\,\|\varphi/\rho\|_{L^2(\Omega\cap B(0,\delta))}
    \le Ch^{1+(n+1)/2}\|\varphi\|_{\Sob},
  \]
  so $\|F_1\|_{S^{-1,2}(\Omega)}\le Ch^{1+(n+1)/2}$. The same
  estimate holds for $F_2=(-\cL+q_2)\tilde u_2$ upon replacing
  $(\Phi,a_0,q_1)$ by $(\bar\Phi,b_0,q_2)$.

  Let
  $u_j=\tilde u_j+w_j$ be exact solutions with
  $w_j=-G_{q_j}F_j$
  (Proposition~\ref{prop:weak-dirichlet}\textup{(a)}). The correction
  terms satisfy $\|w_j\|_{\Sob}\le
  Ch^{1+(n+1)/2}$. By Lemma~\ref{lem:integrals},
  $\|\tilde u_j\|_{L^2}=O(h^{(n+1)/2})$, so each integral containing
  a correction
  is $O(h^{n+2})$ by the Cauchy--Schwarz inequality.
  Lemma~\ref{lem:alessandrini} now gives
  \[
    0=\int_\Omega fu_1u_2=\int_\Omega
    f\,a_0b_0\,\chi^2e^{2\Re\Phi/h}\dd x+O(h^{n+2}).
  \]
  Since $fa_0b_0$ is continuous at $0$ with value $f(0)$,
  Lemma~\ref{lem:integrals} gives
  $|f(0)|\,c\,h^{n+1}\le o(h^{n+1})+O(h^{n+2})$, whence $f(0)=0$.

  For an arbitrary $x_0\in U\cap\Gamma$, we use a left translation
  to move $x_0$ to $0$. Since the operators are left-invariant, the
  translated DN maps agree and, applying the just proved result for
  them, we conclude that $q_1(x_0)-q_2(x_0)=0$.
  Continuity and density of $U\cap\Gamma$ in $U\cap\partial\Omega$ give (a).

  \emph{(b)} Suppose $q_1,q_2$ are smooth on
  $U\cap\overline\Omega$.
  First take $x_0=0\in U\cap\Gamma$ and write $v=(x,y,t)$. Fix an
  integer $k\ge0$.
  We show that if $f=\rho^k g$ near $0$, with $g$ smooth up to the
  boundary, then $g(0)=0$.
  Choose $N>k$ and take the phase $\Phi$ from Lemma~\ref{lem:phase}
  with $M\ge2N+4$.
  Shrink $\delta$ so that $B(0,\delta)\subset U$ and the factorization holds on
  $\overline\Omega\cap B(0,\delta)$. Take a real $\chi\in
  C_0^\infty(B(0,\delta))$
  equal to one on $B(0,\delta/2)$. Applying Lemma~\ref{lem:transport}
  successively
  with a smooth extension of $q_1$ across $\partial\Omega$ gives polynomials
  $a_0,\dots,a_N$ with $a_0(0)=1$ and
  \[
    T_\Phi a_0=O(|v|^{2N+2}),\qquad T_\Phi
    a_k-(-\cL+q_1)a_{k-1}=O(|v|^{2N+2})\quad(1\le k\le N)
  \]
  on $\overline\Omega$ near $0$. Similarly there are $b_0,\dots,b_N$
  for $\bar\Phi$ and $q_2$, with
  $b_0(0)=1$. Put
  \[
    \tilde u_1=\chi e^{\Phi/h}\sum_{k=0}^Nh^ka_k,\qquad\tilde
    u_2=\chi e^{\bar\Phi/h}\sum_{k=0}^Nh^kb_k .
  \]
  By \eqref{eq:conj},
  \begin{multline*}
    (-\cL+q_1)\tilde u_1=-\chi
    e^{\Phi/h}\Big[h^{-2}(\nH\Phi)^2a+h^{-1}T_\Phi a_0
      \\
      +\sum_{k=1}^Nh^{k-1}\big(T_\Phi
    a_k-(-\cL+q_1)a_{k-1}\big)-h^N(-\cL+q_1)a_N\Big]+R_\chi,
  \end{multline*}
  where $a=\sum h^ka_k$ and $R_\chi=-[\cL,\chi](e^{\Phi/h}a)$ is supported in
  $\{\delta/2\le|v|\le\delta\}$, where $e^{\Re\Phi/h}\le
  e^{-c\delta^2/(4h)}$. By Lemma~\ref{lem:integrals}
  (with $k=0$),
  \[
    \|(-\cL+q_1)\tilde u_1\|_{L^2(\Omega)}\le
    C_Nh^{N+(n+1)/2},\qquad\|\tilde u_1\|_{L^2(\Omega)}\le Ch^{(n+1)/2},
  \]
  and the same holds for $\tilde u_2$. Let
  $w_j=-G_{q_j}\big((-\cL+q_j)\tilde u_j\big)\in\Sob_0(\Omega)$.
  Then $u_j=\tilde u_j+w_j$ are solutions, and $\|w_j\|_{L^2}\le
  Ch^{N+(n+1)/2}$. By
  Lemma~\ref{lem:alessandrini},
  \begin{equation}\label{eq:keyidentity}
    0=\int_\Omega fu_1u_2=\int_\Omega
    f\chi^2e^{2\Re\Phi/h}\Big(\sum_{i,j=0}^Nh^{i+j}a_ib_j\Big)\dd
    v+O(h^{N+n+1}).
  \end{equation}
  On the support of $\chi$ we have $f=\rho^kg$ and
  $g\sum_{i,j=0}^N h^{i+j}a_ib_j=g(0)+O(|v|)+O(h)$.
  Substituting in~\eqref{eq:keyidentity} and applying the upper bound
  in Lemma~\ref{lem:integrals} gives
  \[
    g(0)\int_\Omega\rho^k\chi^2e^{2\Re\Phi/h}\dd v
    =O(h^{n+1+k+1/2})+O(h^{N+n+1}).
  \]
  Since $\chi=1$ on $B(0,\delta/2)$, the lower bound in the same lemma gives
  $|g(0)|\le C(h^{1/2}+h^{N-k})$. Letting $h\downarrow0$ proves $g(0)=0$.

  Using left translations as in part~\textup{(a)}, we get $g(p)=0$ whenever
  $p\in U\cap\Gamma$ and $f=\rho^kg$ near $p$. Now take a boundary chart
  $(\rho,y')$ whose boundary patch lies in $U\cap\Gamma$.
  Start with $g_0=f$. If $f=\rho^kg_k$ in the chart, the test gives
  $g_k(0,y')=0$ along its boundary. Taylor's formula in the first
  coordinate gives
  $g_k=\rho g_{k+1}$ with the smooth quotient
  \[
    g_{k+1}(\rho,y')=\int_0^1\partial_\rho g_k(s\rho,y')\,\dd s .
  \]
  By induction $f=\rho^k g_k$ for every $k$. For each multi-index $\alpha$,
  take $k>|\alpha|$. Every term in $\partial^\alpha(\rho^kg_k)$ then
  contains a factor of $\rho$, so $\partial^\alpha f$ vanishes on the boundary
  patch. Such charts cover $U\cap\Gamma$. By continuity and the density of
  $U\cap\Gamma$ in $U\cap\partial\Omega$, all derivatives of $f$ vanish on
  $U\cap\partial\Omega$.
\end{proof}

\begin{remark}\label{rem:translated-phase}
  For $x_0\in\Gamma$, let $L$ be the left translation by $x_0$,
  $L(p)=x_0\cdot p$. Apply
  Lemmas~\ref{lem:phase}--\ref{lem:integrals} at $0$ on $L^{-1}(\Omega)$
  with defining function $\rho\circ L$. Composition with $L^{-1}$ gives the
  phase and amplitudes at $x_0$. Since $L$ is affine and the horizontal fields
  are left-invariant, this preserves polynomial degree and the eikonal and
  transport equations. The comparison $|L^{-1}(p)|\asymp|p-x_0|$ transfers the
  Taylor and decay estimates. It also places the preimage of a ball about $x_0$
  between two balls about $0$ of comparable radii. Since $\det\dd L=1$,
  Lemma~\ref{lem:integrals} on these two balls gives the integral
  bounds at $x_0$.
\end{remark}

\begin{proof}[Proof of Theorem~\ref{thm:quasianalytic}]
  Theorem~\ref{thm:boundary}(b) with $U=\Hn$ shows that the full jet
  of $f=q_1-q_2$
  vanishes on $\partial\Omega$. Each component $I$ of
  $\ell\cap\Omega$ is a bounded open
  segment with endpoints on $\partial\Omega$. Choose the endpoint $p$
  from which $I$ is
  parametrized by $p+\tau e$, $0<\tau<b$. Let $F$ be the specified extension of
  $\tau\mapsto f(p+\tau e)$ to an open interval containing $[0,b]$.
  For each $k\ge0$,
  \[
    F^{(k)}(0)=\lim_{\tau\downarrow0}(e\cdot\nabla)^k f(p+\tau e)=0 .
  \]
  The identity principle for analytic or quasianalytic functions
  \cite[Section~1.3]{Hor83} gives $F=0$ throughout that interval.
  Every point of $\Omega$
  belongs to such a segment, proving the theorem.
  This analytic
  continuation argument goes back to Kohn and Vogelius \cite{KV85}.
\end{proof}

\begin{remark}
  Theorem~\ref{thm:quasianalytic} also holds for $q_j\in
  L^\infty(\Omega)$ that are smooth
  up to $\partial\Omega$ in a boundary neighbourhood, provided their
  difference has a
  representative whose restrictions to the segments $I$ have the
  stated extensions and
  which agrees with the smooth representative in that neighbourhood.
\end{remark}

\section{Potentials independent of $t$}\label{sec:tindep}
For $n=1$ we need the two-dimensional uniqueness theorem in a
form in which the difference of the potentials is replaced by an
arbitrary weight.

\begin{proposition}\label{prop:BIY}
  Let $X\subset\R^2$ be a bounded domain with smooth boundary, let
  $Q_1,Q_2\in L^p(X)$ for some
  $p>2$, and let $F\in L^2(X)$. If $\int_XF\,w_1w_2\dd x=0$ for all
  $w_j\in H^1(X)$ with
  $(-\Delta+Q_j)w_j=0$ in $X$, $j=1,2$, then $F=0$.
\end{proposition}

\begin{proof}
  We follow the arXiv numbering of Bl\aa sten, Imanuvilov and
  Yamamoto \cite{BIY15}
  and write $q_j=-Q_j$ for their convention $\Delta+q_j$. The proof of their
  Theorem~2.2 uses equality of Cauchy data through the identity
  $\int_X(q_1-q_2)u_1u_2\dd x=0$. Their Proposition~4.3 and formulas
  (24) and (27)
  give CGO solutions $u_j\in H^1(X)$ depending on $x_0\in X$ and a
  large parameter
  $\tau$. Each $u_j$ is constructed from $q_j$ alone.
  Insert these solutions in $\int_X F u_1u_2=0$. Applying Fubini's
  theorem to the Cauchy
  operators $\partial^{-1}$ and $\bar\partial^{-1}$ gives the
  expansion (40) of \cite{BIY15}
  with $F$ as the weight. Its four terms satisfy the following estimates.
  \begin{enumerate}[label=(\roman*)]
    \item The stationary-phase error tends to zero in $L^2(X)$ as a
      function of $x_0$,
      by \cite[Lemma~3.3]{BIY15}.
    \item[(ii), (iii)] The two mixed terms contain Cauchy transforms
      of the weight.
      In \cite[(35), (36)]{BIY15} the estimates use the $L^2$ norm of
      the input to
      $\bar\partial^{-1}$ or $\partial^{-1}$ and the $L^p$ bound on
      the corresponding potential.
      Each is bounded in $L^2(X;\dd x_0)$ by $C\tau^{-\tilde
      s}\|F\|_{L^2(X)}$ for some $\tilde s>0$.
    \item[(iv)] The remainder is bounded in $L^2(X;\dd x_0)$ by
      $\frac12\|F\|_{L^2(X)}$
      for sufficiently large $\tau$, by \cite[(37), (38)]{BIY15}.
  \end{enumerate}
  The constants depend only on $X$, $p$ and the $L^p$ norms of the potentials.
  Combining these estimates gives
  \[
    \|F\|_{L^2(X)}\le\Big(\frac12+2C\tau^{-\tilde
    s}\Big)\|F\|_{L^2(X)}+o(1)\qquad(\tau\to\infty),
  \]
  and hence $F=0$.
\end{proof}

\begin{proof}[Proof of Theorem~\ref{thm:tindep}]
  Let $D\subset\R^{2n}$ be the projection of $\Omega$ onto the
  $z$-variables and let
  $\ell(z)=|\{t:(z,t)\in\Omega\}|$. The fibre length $\ell$ is
  bounded, measurable and
  positive on $D$, and $Q_j\in L^\infty(D)$. Given a weak solution
  $w\in H^1(D)$ of
  $(-\Delta+Q_j)w=0$, set $u(z,t)=w(z)$. Since $X_ku=\partial_{x_k}w$ and
  $Y_ku=\partial_{y_k}w$, integration along the fibres gives
  \[
    \|u\|_{L^2(\Omega)}^2+\|\nH u\|_{L^2(\Omega)}^2
    =\int_D\ell(|w|^2+|\nabla w|^2)\dd z<\infty .
  \]
  For $\varphi\in C_0^\infty(\Omega)$, extend $\varphi$ by zero and put
  $\Phi(z)=\int_\R\varphi(z,t)\dd t$. Then $\Phi\in C_0^\infty(D)$ and
  $\int_\R\partial_t\varphi(z,t)\dd t=0$. Fubini's theorem and the
  weak equation for $w$ give
  \[
    B_{q_j}(u,\varphi)=\int_D\big(\nabla w\cdot\nabla\Phi+Q_jw\Phi\big)\dd z
    +2\int_D\big(y\cdot\nabla_xw-x\cdot\nabla_yw\big)\Big(\int\partial_t\varphi\dd
    t\Big)\dd z=0 .
  \]
  Thus each $w_j$ lifts to a solution for $q_j$. Since the DN maps agree,
  Lemma~\ref{lem:alessandrini} applied to a pair of such solutions yields
  \begin{equation}\label{eq:2Didentity}
    \int_DF\,w_1w_2\dd z=0,\qquad F=(Q_1-Q_2)\ell\in L^\infty(D),
  \end{equation}
  for all $H^1(D)$-solutions $w_j$ of $(-\Delta+Q_j)w_j=0$ in $D$.

  When $n\ge2$, extend $Q_j$ and $F$ by zero to $\R^{2n}$. Given
  $\xi\in\R^{2n}$, choose orthonormal
  $e',e''\perp\xi$ (possible since $2n\ge4$) and, for $r>|\xi|/2$, put
  $\zeta_{1,2}=-\frac
  i2\xi\pm\big(re'+i(r^2-|\xi|^2/4)^{1/2}e''\big)$. Then
  $\zeta_j\cdot\zeta_j=0$ and
  $\zeta_1+\zeta_2=-i\xi$. By \cite{SU87} there are solutions
  $w_j=e^{\zeta_j\cdot z}(1+r_j)$ of
  $(-\Delta+Q_j)w_j=0$ in $\R^{2n}$ with $\|r_j\|_{L^2(D)}\le C/r$.
  Inserting them in
  \eqref{eq:2Didentity} and letting $r\to\infty$ gives $\hat
  F(\xi)=0$. Hence $F=0$.

  When $n=1$, let $X$ be an open disc containing $\overline D$ and
  extend $Q_j$ and $F$ by zero
  to $X$. If $w_j\in H^1(X)$ solves $(-\Delta+Q_j)w_j=0$ in $X$, then
  its restriction to $D$ is an
  $H^1(D)$-solution in $D$, so \eqref{eq:2Didentity} gives
  $\int_XF\,w_1w_2\dd z=0$. By
  Proposition~\ref{prop:BIY}, $F=0$.

  In either dimension $\ell>0$ on $D$, so $F=0$ gives $Q_1=Q_2$
  almost everywhere
  on $D$. Lifting this equality to $\Omega$ gives $q_1=q_2$ almost everywhere.
\end{proof}

\begin{remark}
  For $n\ge2$ only the CGO solutions of \cite{SU87} are needed. For
  $n=1$, the weight $\ell$ prevents
  a direct appeal to the statement of the two-dimensional uniqueness
  theorem, which is why
  Proposition~\ref{prop:BIY} is formulated with an arbitrary $F$.
\end{remark}

\section{One potential independent of $t$}\label{sec:fibre-monotone}

\begin{proof}[Proof of Theorem~\ref{thm:fibre-monotone}]
  Write $D=\pi(\Omega)$, where $\pi(z,t)=z$.
  Almost every $z_0\in D$ is a regular value of $\pi|_{\partial\Omega}$ by
  Sard's theorem. At each point over a regular value the boundary is
  locally a graph
  $t=\psi(z)$. We can also discard the projections of the
  characteristic points on
  these graphs. Indeed, on such a graph the characteristic equations are
  $F_{x_j}:=\partial_{x_j}\psi-2y_j=0$ and
  $F_{y_j}:=\partial_{y_j}\psi+2x_j=0$ for all $j$.
  Since $\partial_{y_1}F_{x_1}-\partial_{x_1}F_{y_1}=-4$, at least one of these
  two components has nonzero gradient at each common zero. Locally
  its zero set is a
  smooth hypersurface in $\R^{2n}$, hence has measure zero. Countably many such
  neighbourhoods cover the characteristic set in the graph charts.
  Consequently, outside a null set in $D$, every endpoint of every
  vertical fibre
  component lies on a non-characteristic graph with $\partial_t\rho\ne0$.
  Choose a countable cover by such graph patches.
  On each patch choose the sign of $s=\pm(t-\psi(z))$ so that a strip
  $0<s<s_*$ lies in $\Omega$, shrinking the patch as needed.

  Let $b(z,s)$ be a bounded measurable function on the strip with interior
  essential limit $b^0(z)$ as $s\downarrow0$ for almost every $z$. This trace is
  measurable as a limit of averages in $s$. At $p=(z_0,\psi(z_0))$, consider
  probability measures $\mu_h$ supported in the strip with density bounded by
  $Ch^{-n-1}\exp(-c|z-z_0|^2/h-cs/h)$ with respect to $\dd z\,\dd s$.
  For almost every $z_0$,
  \begin{equation}\label{eq:fibre-trace-average}
    \lim_{h\downarrow0}\int |b(z,s)-b^0(z_0)|^2\dd\mu_h=0 .
  \end{equation}
  Indeed, for $1/k<s_*$ the functions
  $m_k(z)=\mathop{\rm ess\,sup}_{0<s<1/k}|b(z,s)-b^0(z)|$ decrease to zero
  almost everywhere. Fix a common Lebesgue point $z_0$ of $b^0$ and all $m_k$
  where this convergence holds. For fixed $k$, the contribution of $s\ge1/k$ is
  $O(e^{-c/(kh)})$. On $s<1/k$ the integrand is bounded by
  $2m_k(z)^2+2|b^0(z)-b^0(z_0)|^2$. Integrating the density bound in $s$ leaves
  a constant multiple of a normalized Gaussian in $\R^{2n}$. Lebesgue
  differentiation and boundedness thus bound the limsup by $C'm_k(z_0)^2$,
  with $C'$ independent of $k$. Letting $k\to\infty$
  proves~\eqref{eq:fibre-trace-average}.

  On a boundary graph as above, let $q_j^0(z)$ denote the interior endpoint
  limit along the fibre, understood as an essential limit. It exists for almost
  every $z$ by constancy for $q_1$ and bounded monotonicity for $q_2$.
  At $p=(z_0,\psi(z_0))$ take the conjugate trial functions
  $\chi a_0 e^{\Phi/h}$ and $\overline{\chi a_0 e^{\Phi/h}}$ from the proof of
  Theorem~\ref{thm:boundary}\textup{(a)}, with $a_0(p)=1$ and the
  cutoff supported
  in the graph patch. The residual and correction estimates there use only
  boundedness of the potentials. Equality of the DN maps therefore gives
  \[
    \int_\Omega(q_1-q_2)W_h\dd x=O(h^{n+2}),\qquad
    W_h=\chi^2|a_0|^2e^{2\Re\Phi/h}.
  \]
  By Lemma~\ref{lem:integrals}, the mass of $W_h$ is comparable to $h^{n+1}$.
  Since $\rho\asymp s$ on the patch, Lemma~\ref{lem:phase}\textup{(iii)} gives
  the density bound for~\eqref{eq:fibre-trace-average} after normalization.
  Dividing the integral by its mass and applying~\eqref{eq:fibre-trace-average}
  to both potentials gives $q_2^0(z_0)=q_1^0(z_0)=Q(z_0)$ almost everywhere
  on the base of the patch. Taking the union of the exceptional sets over the
  countable cover, we obtain this equality at both endpoints of every fibre
  component for almost every $z$. The monotone representative of $q_2$ lies
  between these equal limits, so $q_2=Q(z)$ a.e. on each such component.
  Fubini's theorem gives $q_1=q_2$ a.e. in $\Omega$.
\end{proof}

\section{Ordered potentials}\label{sec:ordered}

\begin{lemma}[weak maximum principle]\label{lem:maxprinciple}
  Let $-\cL+q$ be positive definite, $c\ge0$ a constant, and
  $w\in\Sob(\Omega)$ with
  $w-c\in\Sob_0(\Omega)$. If $B_q(w,\varphi)\ge0$ for all
  $\varphi\in\Sob_0(\Omega)$ with $\varphi\ge0$, then $w\ge0$.
\end{lemma}

\begin{proof}
  By Lemma~\ref{lem:sobolev}(c), $w^-\in\Sob_0(\Omega)$, and $\nH
  w\cdot\nH w^-=-|\nH w^-|^2$,
  $ww^-=-(w^-)^2$ a.e. Hence $0\le B_q(w,w^-)=-B_q(w^-,w^-)$, so $w^-=0$.
\end{proof}

\begin{lemma}[positivity]\label{lem:positivity}
  Let $M\ge0$ and let $u_M\in\Sob(\Omega)$ solve $(-\cL+M)u_M=0$,
  $u_M-1\in\Sob_0(\Omega)$. Then
  $u_M\in C^\infty(\Omega)$ and $0<u_M\le1$ in $\Omega$.
\end{lemma}

\begin{proof}
  Lemma~\ref{lem:maxprinciple}, applied to $u_M$ and to $1-u_M$ (note
  $B_M(1-u_M,\varphi)=M\int\varphi\ge0$), gives $0\le u_M\le1$. The
  operator $\cL-M$ is a H\"ormander
  operator, hence hypoelliptic \cite{Hor67}, so $u_M\in
  C^\infty(\Omega)$. By Bony's strong maximum
  principle \cite{Bon69}, applied to $-u_M\le0$, which satisfies
  $(\cL-M)(-u_M)=0$ with $-M\le0$, either
  $u_M>0$ in $\Omega$ or $u_M\equiv0$ in the connected set $\Omega$.
  The latter would give
  $1=1-u_M\in\Sob_0(\Omega)$, contradicting Lemma~\ref{lem:sobolev}(a).
\end{proof}

\begin{lemma}[monotonicity]\label{lem:monotone}
  Let $q_1\le q_2$ with $-\cL+q_1$ positive definite, let
  $g\in\Sob(\Omega)$ be real, and let $u_j$ be
  the solution for $q_j$ with data $g$. Then, with $f=q_2-q_1$,
  \begin{equation}\label{eq:monotone}
    \int_\Omega fu_2^2\dd
    x\le\langle(\DNpot_{q_2}-\DNpot_{q_1})g,g\rangle\le\int_\Omega fu_1^2\dd x .
  \end{equation}
\end{lemma}

\begin{proof}
  Both $B_{q_j}$ are positive definite, so $u_j$ minimizes
  $B_{q_j}(v,v)$ over $v\in g+\Sob_0(\Omega)$,
  since $B_{q_j}(v,v)=B_{q_j}(u_j,u_j)+B_{q_j}(v-u_j,v-u_j)$. Hence
  $\langle\DNpot_{q_1}g,g\rangle=B_{q_1}(u_1,u_1)\le
  B_{q_1}(u_2,u_2)=\langle\DNpot_{q_2}g,g\rangle-\int fu_2^2$, and
  $\langle\DNpot_{q_2}g,g\rangle=B_{q_2}(u_2,u_2)\le
  B_{q_2}(u_1,u_1)=\langle\DNpot_{q_1}g,g\rangle+\int fu_1^2$.
\end{proof}

\begin{proof}[Proof of Theorem~\ref{thm:ordered}]
  Let $f=q_2-q_1\ge0$ and let $u_j$ be the solutions with data $g=1$.

  \emph{Lower comparison.} Let
  $M\ge\max(0,\operatorname{ess\,sup}q_2)$. Since $-\cL+q_2$ is positive
  definite, Lemma~\ref{lem:maxprinciple} gives $u_2\ge0$. Then
  $w=u_2-u_M\in\Sob_0(\Omega)$ satisfies
  $B_M(w,\varphi)=\int_\Omega(M-q_2)u_2\varphi\ge0$ for
  $\varphi\ge0$, so $w\ge0$, i.e.\ $u_2\ge u_M$.

  (a) If $\langle(\DNpot_{q_2}-\DNpot_{q_1})1,1\rangle=0$, then
  \eqref{eq:monotone}
  gives $\int_\Omega f u_2^2=0$. Since $u_2\ge u_M>0$ by
  Lemma~\ref{lem:positivity},
  we obtain $f=0$ a.e.

  (b) Since $D$ is bounded, both extrema defining the directional
  width are Lipschitz functions of $e$, with Lipschitz constant at
  most $\sup_{z\in D}|z|$. Compactness of $S^{2n-1}$ gives a
  minimizing direction $e$. Put $a=\inf_{z\in D}e\cdot z$,
  $b=\sup_{z\in D}e\cdot z$ and $m=(a+b)/2$, so that $W=b-a$. Set
  \[
    v(x,y,t)=\frac{\cosh(\sqrt M\,(e\cdot z-m))}{\cosh(\sqrt M\,W/2)} .
  \]
  Then $0<v\le1$ on $\Omega$, and $\cL v=\Delta_{x,y}v=Mv$ since $v$
  is independent of $t$ and $|e|=1$. Thus for
  $w=u_2-v$ and each nonnegative $\varphi\in\Sob_0(\Omega)$,
  $B_{q_2}(w,\varphi)=\int_\Omega(M-q_2)v\varphi\ge0$.
  Lemma~\ref{lem:sobolev}(c), with $c=1-v$ and $\varphi=u_2-1$, gives
  $w^-\in\Sob_0(\Omega)$.
  Testing with $w^-$ yields $0\le-B_{q_2}(w^-,w^-)$, hence $u_2\ge v$.
  In particular $u_2\ge1/\cosh(\sqrt M\,W/2)$ throughout $\Omega$ up
  to a null set.
  Also $u_1\ge0$ and $B_{q_1}(1-u_1,\varphi)=\int_\Omega q_1\varphi\ge0$
  for $\varphi\ge0$, so Lemma~\ref{lem:maxprinciple} gives $u_1\le1$.
  Both bounds in \eqref{eq:stability} now follow from
  \eqref{eq:monotone} with $g=1$.
\end{proof}

\begin{corollary}\label{cor:ordered}
  \begin{enumerate}[label=\textup{(\roman*)}]
    \item If $q\ge0$ and $\DNpot_q=\DNpot_0$, then $q=0$.
    \item If $-\cL+q_1$ and $-\cL+q_2$ are positive definite,
      $\DNpot_{q_1}=\DNpot_{q_2}$ and $q_1\neq q_2$, then
      $q_1-q_2$ is positive on a set of positive measure and negative
      on a set of positive measure.
  \end{enumerate}
\end{corollary}

The monotonicity inequality \eqref{eq:monotone} is classical for
elliptic equations
\cite{Geb08,Har09,KSS97}.

\section{The conductivity equation}\label{sec:conductivity}

\subsection{Setting}
Let $\gamma\in L^\infty(\Omega)$ be real-valued with $\gamma\ge
c_0>0$ a.e., and put
\[
  E_\gamma(u,v)=\int_\Omega\gamma\,\nH u\cdot\nH v\dd x,\qquad
  u,v\in\Sob(\Omega).
\]
By Lemma~\ref{lem:sobolev}(a), $E_\gamma$ is coercive on
$\Sob_0(\Omega)$. Hence for every $g\in\Sob(\Omega)$
there is a unique $u=u_g\in\Sob(\Omega)$ with $u-g\in\Sob_0(\Omega)$
and $E_\gamma(u,\varphi)=0$ for all
$\varphi\in\Sob_0(\Omega)$, i.e.\ a weak solution of
\begin{equation}\label{eq:conductivity}
  \operatorname{div}_H(\gamma\nH u):=\sum_{j=1}^{2n}V_j(\gamma
  V_ju)=0\quad\text{in }\Omega,\qquad u-g\in\Sob_0(\Omega).
\end{equation}
The DN map $\DNcond_\gamma:\cT\to\cT^*$ is $\langle\DNcond_\gamma
g,h\rangle=E_\gamma(u_g,h)$. It is symmetric, and,
exactly as in Lemma~\ref{lem:alessandrini},
\begin{equation}\label{eq:alessandrini-cond}
  \langle(\DNcond_{\gamma_1}-\DNcond_{\gamma_2})g,h\rangle=\int_\Omega(\gamma_1-\gamma_2)\,\nH
  u_1\cdot\nH u_2\dd x,
\end{equation}
where $u_1$ solves \eqref{eq:conductivity} for $\gamma_1$ with data
$g$ and $u_2$ for $\gamma_2$ with
data $h$. We write $L_\gamma u=\operatorname{div}_H(\gamma\nH u)$
when $\gamma$ is $C^1$. Since the $V_j$
are divergence free, $E_\gamma(u,\varphi)=-\int_\Omega(L_\gamma
u)\varphi$ for $u\in C^2(\overline\Omega)$ and
$\varphi\in\Sob_0(\Omega)$.

\subsection{Linearization}
\begin{proof}[Proof of Theorem~\ref{thm:conductivity}\textup{(a)}]
  As in Lemma~\ref{lem:analytic}, a Neumann series shows that
  $\gamma\mapsto\DNcond_\gamma$ is real-analytic near
  $\gamma\equiv1$ in $L^\infty(\Omega)$, with derivative $\langle
  d\DNcond_1[f]g,h\rangle=\int_\Omega f\,\nH u^0_g\cdot\nH u^0_h$.
  If $d\DNcond_1[f]=0$, then $\int_\Omega f\,\nH u_1\cdot\nH u_2=0$
  for all $\cL$-harmonic polynomials $u_1,u_2$.
  Since $V_j^2(u_1u_2)=u_1V_j^2u_2+2V_ju_1\,V_ju_2+u_2V_j^2u_1$, we have
  $\cL(u_1u_2)=u_1\cL u_2+u_2\cL u_1+2\nH u_1\cdot\nH u_2=2\nH
  u_1\cdot\nH u_2$ for such $u_1,u_2$, and by the proof of
  Theorem~\ref{thm:linear} the products $u_1u_2$ span all
  polynomials. By Lemma~\ref{lem:Lonto},
  $\cL$ maps polynomials onto polynomials, so $\int_\Omega fP\dd x=0$
  for every polynomial $P$, and $f=0$.
\end{proof}

\subsection{Boundary determination}
Let $\gamma$ be smooth and let $\Phi$ be a complex function. Since
$V_j(e^{\Phi/h}a)=e^{\Phi/h}(h^{-1}aV_j\Phi+V_ja)$,
\[
  V_j\big(\gamma V_j(e^{\Phi/h}a)\big)=e^{\Phi/h}\Big[h^{-2}\gamma
    a(V_j\Phi)^2+h^{-1}\big(\gamma V_j\Phi\,V_ja+V_j(\gamma
  aV_j\Phi)\big)+V_j(\gamma V_ja)\Big],
\]
and $V_j(\gamma aV_j\Phi)=a\,V_j(\gamma V_j\Phi)+\gamma
V_j\Phi\,V_ja$. Summing over $j$ and using
$\sum_jV_j\Phi\,V_ja=\cV_\Phi a$, we obtain
\begin{equation}\label{eq:conj-cond}
  L_\gamma(e^{\Phi/h}a)=e^{\Phi/h}\Big[h^{-2}\gamma(\nH\Phi)^2a+h^{-1}T^\gamma_\Phi
  a+L_\gamma a\Big],
  \qquad T^\gamma_\Phi=2\gamma\cV_\Phi+L_\gamma\Phi ;
\end{equation}
for $\gamma\equiv1$ this is \eqref{eq:conj}.

\begin{proof}[Proof of Theorem~\ref{thm:conductivity}\textup{(b)}]
  Let $f=\gamma_1-\gamma_2$ and first fix $x_0\in U\cap\Gamma$. Work
  on a ball in $U$
  whose boundary patch is non-characteristic, with $\Phi$, $\delta$
  and $\chi$ as in
  Section~\ref{sec:boundary}. Note that
  \[
    \nH\Phi\cdot\nH\bar\Phi=\sum_j|V_j\Phi|^2=:|\nH\Phi|^2,\qquad
    d_0:=|\nH\Phi(x_0)|^2=2|\nH\rho(x_0)|^2>0 .
  \]

  \emph{Smooth case.} Fix $N$ and take $M\ge2N+4$. Since
  $\gamma_1(x_0)>0$, the constant-coefficient
  part of $T^{\gamma_1}_\Phi$ at $x_0$ is $2\gamma_1(x_0)\cV\neq0$,
  so the proof of
  Lemma~\ref{lem:transport} gives polynomials $a_0,\dots,a_N$ with $a_0(x_0)=1$,
  $T^{\gamma_1}_\Phi a_0=O(|v|^{2N+2})$ and $T^{\gamma_1}_\Phi
  a_k+L_{\gamma_1}a_{k-1}=O(|v|^{2N+2})$ for
  $1\le k\le N$; similarly $b_0,\dots,b_N$ for $\gamma_2$ and
  $\bar\Phi$. With $\tilde u_1,\tilde u_2$ defined
  as in the proof of Theorem~\ref{thm:boundary}, \eqref{eq:conj-cond}
  and Lemma~\ref{lem:integrals}
  give $\|L_{\gamma_j}\tilde u_j\|_{L^2}\le Ch^{N+(n+1)/2}$ and
  $\|\nH\tilde u_j\|_{L^2}\le Ch^{-1+(n+1)/2}$. Let
  $w_j\in\Sob_0(\Omega)$ be the weak solutions of
  $L_{\gamma_j}w_j=-L_{\gamma_j}\tilde u_j$, i.~e.,
  $E_{\gamma_j}(w_j,\varphi)=\int_\Omega(L_{\gamma_j}\tilde u_j)\varphi$ for all
  $\varphi\in\Sob_0(\Omega)$. Then $u_j=\tilde u_j+w_j$ are solutions
  of $L_{\gamma_j}u_j=0$
  and $\|w_j\|_{\Sob}\le Ch^{N+(n+1)/2}$.
  Since
  \[
    \nH\tilde u_1\cdot\nH\tilde
    u_2=h^{-2}\chi^2e^{2\Re\Phi/h}\big(|\nH\Phi|^2a_0b_0+O(h)\big)+O(e^{-c/h}),
  \]
  \eqref{eq:alessandrini-cond} gives
  \[
    0=\int_\Omega
    f\chi^2e^{2\Re\Phi/h}\big(|\nH\Phi|^2a_0b_0+O(h)\big)\dd x+O(h^{N+n+2}).
  \]
  The leading amplitude $|\nH\Phi|^2a_0b_0$ has value $d_0>0$ at $x_0$.
  The induction in the proof of Theorem~\ref{thm:boundary}(b) gives
  the vanishing of
  all derivatives of $f$ on $U\cap\Gamma$. Their continuity and
  Lemma~\ref{lem:Gamma}
  extend the conclusion to $U\cap\partial\Omega$.

  \emph{Continuous case.} Take $\tilde u_1=\chi e^{\Phi/h}$, $\tilde
  u_2=\chi e^{\bar\Phi/h}$ with $M\ge4$, so that
  $\|\nH\tilde u_j\|_{L^2}\le Ch^{(n-1)/2}$. Write
  $\gamma_j=\gamma_j(x_0)+\delta_j$, where $\delta_j$ is continuous
  on $U\cap\overline\Omega$ and $\delta_j(x_0)=0$. For
  $\varphi\in\Sob_0(\Omega)$,
  \[
    E_{\gamma_j}(\tilde
    u_j,\varphi)=-\gamma_j(x_0)\int_\Omega(\cL\tilde u_j)\varphi\dd
    x+\int_\Omega\delta_j\nH\tilde u_j\cdot\nH\varphi\dd x .
  \]
  By \eqref{eq:conj}, Lemma~\ref{lem:integrals} and
  Lemma~\ref{lem:hardy} (with $\delta\le r$), the first term
  is bounded by
  \[
    C\|\rho\,\cL\tilde u_j\|_{L^2}\|\varphi\|_{\Sob}\le
    Ch^{(n+1)/2}\|\varphi\|_{\Sob}.
  \]
  For the second term,
  splitting $\Omega\cap B(x_0,\delta)$ into $\{|v|<\eta\}$ and
  $\{|v|\ge\eta\}$ and using Lemma~\ref{lem:integrals}, we obtain
  \[
    \|\delta_j\nH\tilde u_j\|_{L^2}^2\le Ch^{-2}\Big(\sup_{\Omega\cap
    B(x_0,\eta)}|\delta_j|^2\,h^{n+1}+e^{-c\eta^2/h}\Big)
  \]
  for every $\eta>0$, so $\|\delta_j\nH\tilde
  u_j\|_{L^2}=o(h^{(n-1)/2})$. Hence the weak solutions
  $w_j\in\Sob_0(\Omega)$ of
  $L_{\gamma_j}(w_j)=-L_{\gamma_j}(\tilde u_j)$
  satisfy
  $\|w_j\|_{\Sob}=o(h^{(n-1)/2})$. Since $u_j=\tilde u_j+w_j$ are
  solutions of $L_{\gamma_j}u_j=0$, by \eqref{eq:alessandrini-cond}
  \[
    0=\int_\Omega f\nH u_1\cdot\nH u_2\dd x=h^{-2}\int_\Omega
    f|\nH\Phi|^2\chi^2e^{2\Re\Phi/h}\dd x+o(h^{n-1}).
  \]
  The continuous factor $f|\nH\Phi|^2$ has value $f(x_0)d_0$ at $x_0$.
  Lemma~\ref{lem:integrals} gives $|f(x_0)|d_0ch^{n-1}\le o(h^{n-1})$, whence
  $f(x_0)=0$. Continuity of $f$ and density of $U\cap\Gamma$ then
  give $f=0$ on
  $U\cap\partial\Omega$.
\end{proof}

\begin{proof}[Proof of Theorem~\ref{thm:conductivity}\textup{(c)}]
  Part (b) with $U=\Hn$ shows that the full jet of
  $\gamma_1-\gamma_2$ vanishes on
  $\partial\Omega$. The endpoint argument in the proof of
  Theorem~\ref{thm:quasianalytic}
  applied to this difference yields (c).
\end{proof}

\begin{proof}[Proof of Theorem~\ref{thm:conductivity}\textup{(d)}]
  For $\gamma_1,\gamma_2\in C(\overline\Omega)$, part~\textup{(b)}
  with $U=\Hn$
  gives equality on $\partial\Omega$. For almost every $z$, continuity and the
  fibre hypotheses give $\gamma_1=g(z)$ throughout each fibre component and
  $\gamma_2$ monotone there. The two endpoint values of $\gamma_2$ therefore
  equal $g(z)$, so $\gamma_2=g(z)$ throughout the component.

  For bounded measurable conductivities, use the boundary graphs
  constructed in
  the proof of Theorem~\ref{thm:fibre-monotone}. On each graph $t=\psi(z)$,
  both conductivities have interior essential limits along almost every fibre,
  by constancy for $\gamma_1$ and bounded monotonicity for $\gamma_2$. Fix a
  base point $z_0$ at which~\eqref{eq:fibre-trace-average} holds for both
  coefficients, and denote these limits by $a_j$, with $a_1=g(z_0)$.
  Take $v_h=\chi e^{\Phi/h}$ as in the proof of part~\textup{(b)}, centred at
  $p=(z_0,\psi(z_0))$ with cutoff supported in the graph patch. By
  Lemmas~\ref{lem:phase} and~\ref{lem:integrals},
  $A_h=\|\nH v_h\|_2^2\asymp h^{n-1}$. The density $|\nH v_h|^2/A_h$
  satisfies the bound used in~\eqref{eq:fibre-trace-average}, since $\rho$ is
  comparable to the vertical distance from the graph. Applying that
  estimate gives
  \[
    \|(\gamma_j-a_j)\nH v_h\|_2=o(A_h^{1/2}).
  \]

  Let $u_{j,h}$ be the $\gamma_j$-solution with the trace of $v_h$ and write
  $w_{j,h}=u_{j,h}-v_h\in\Sob_0(\Omega)$. The constant-coefficient
  estimate in the
  proof of part~(b) gives
  $|E_1(v_h,\bar\varphi)|\le C h^{(n+1)/2}\|\varphi\|_{\Sob}$ for
  $\varphi\in\Sob_0(\Omega)$. Splitting $\gamma_j=a_j+(\gamma_j-a_j)$
  and applying
  this bound and the Cauchy--Schwarz inequality yields
  $|E_{\gamma_j}(v_h,\bar\varphi)|=o(A_h^{1/2})\|\varphi\|_{\Sob}$.
  Testing the equation for $w_{j,h}$ with $\overline{w_{j,h}}$ and
  using coercivity
  gives $\|\nH w_{j,h}\|_2=o(A_h^{1/2})$.
  With $f_h=[v_h]\in\cT$ (complexified), energy orthogonality now gives
  \[
    \langle\DNcond_{\gamma_j} f_h,\bar f_h\rangle
    =E_{\gamma_j}(v_h,\bar v_h)-E_{\gamma_j}(w_{j,h},\overline{w_{j,h}})
    =a_j A_h+o(A_h).
  \]
  In the last equality the error from replacing $\gamma_j$ by $a_j$
  in the first
  energy is bounded by $\|(\gamma_j-a_j)\nH v_h\|_2 A_h^{1/2}$.
  Since both DN maps give the same pairing for $f_h$, division by
  $A_h$ and passage
  to the limit give $a_2=a_1=g(z_0)$. Taking the union of the exceptional sets
  over the countable graph cover gives this equality at both
  endpoints of every
  fibre component for almost every $z$. Monotonicity then gives
  $\gamma_2=g(z)$
  a.e. on each such component, and Fubini's theorem yields $\gamma_1=\gamma_2$
  a.e. in $\Omega$.
\end{proof}

\subsection{Reduction to the Schr\"odinger equation}
In the Euclidean setting, the classical Liouville substitution
$v=\sqrt{\gamma}\,u$
transforms $\operatorname{div}(\gamma\nabla u)=0$ into $(-\Delta+q)v=0$ with
$q=(\Delta\sqrt{\gamma})/\sqrt{\gamma}$ for a positive $C^2$ conductivity
$\gamma$~\cite[eq.~(1.5)]{Uhl98}. Brown gives the equivalence for
weak solutions
and the corresponding identity for the bilinear forms~\cite[Lemma~12.2 and
eq.~(12.3)]{Bro09}.
The same substitution works directly on $\Hn$.
Applying the product rule to each horizontal field $V_j$ gives
\[
  \operatorname{div}_H(\gamma\nH u)
  =\sqrt{\gamma}\,\cL v-v\,\cL\sqrt{\gamma},
\]
so the potential in $(-\cL+q_\gamma)v=0$ is
$q_\gamma=(\cL\sqrt{\gamma})/\sqrt{\gamma}$.
Below
we carry out the calculation in the weak formulation to keep
track of the boundary term
in the DN map.

In this subsection $\partial\Omega$ is smooth and $\rho\in
C^\infty(\Hn)$ is a defining function with
$\Omega=\{\rho>0\}$, so that $\rho\asymp\dist(\cdot,\partial\Omega)$
on $\overline\Omega$. Let
$S^{1,1}(\Omega)=\{F\in L^1(\Omega):\nH F\in L^1(\Omega)\}$ with norm
$\|F\|_{L^1}+\|\nH F\|_{L^1}$. If
$v,\psi\in\Sob(\Omega)$, then $v\psi\in S^{1,1}(\Omega)$ and
$\nH(v\psi)=v\nH\psi+\psi\nH v$, by approximation
with smooth functions \cite[Theorem~1.2.3]{FSSC96}. For $a\in
C^2(\overline\Omega)$ and $F\in S^{1,1}(\Omega)$ put
\[
  R_a(F)=\int_\Omega\big(\nH a\cdot\nH F+(\cL a)F\big)\dd x ,
\]
a continuous linear functional on $S^{1,1}(\Omega)$; formally, it is
the boundary integral of
$F\,\nH a\cdot N_H$. Fix $\chi\in C^\infty(\R)$ with $\chi=0$ on
$(-\infty,1]$ and $\chi=1$ on $[2,\infty)$, and put
$\chi_\eps=\chi(\rho/\eps)$ and
$S_\eps=\{x\in\Omega:\eps\le\rho(x)\le2\eps\}$. For
$\eta\in C_0^\infty(\Hn)$ and $F\in L^1_{\rm loc}$ we use the convolution
$(\eta*F)(x)=\int\eta(y)F(y^{-1}x)\dd y$, which commutes with the
left-invariant fields $V_j$.

\begin{lemma}\label{lem:Rvanish}
  Let $a\in C^2(\overline\Omega)$.
  \begin{enumerate}[label=\textup{(\roman*)}]
    \item $R_a(F)=0$ if $F\in S^{1,1}(\Omega)$ has compact support in
      $\Omega$, and if $F=\varphi G$ with
      $\varphi\in\Sob_0(\Omega)$ and $G\in\Sob(\Omega)$.
    \item $R_a(cG)=0$ if $c\in C^1(\overline\Omega)$ vanishes on
      $\partial\Omega$ and $G\in S^{1,1}(\Omega)$.
    \item If $b\in C^2(\overline\Omega)$ and $b=0$, $\nabla b=0$ on
      $\partial\Omega$, then $R_b(G)=0$ for all
      $G\in S^{1,1}(\Omega)$.
    \item If $c\in C^1(\overline\Omega)$ vanishes on $\partial\Omega$
      and $g\in\Sob(\Omega)$, then $cg\in\Sob_0(\Omega)$.
  \end{enumerate}
\end{lemma}

\begin{proof}
  (i) Let $F$ have compact support and let $\eta_k$ be an approximate
  identity. Then
  $\eta_k*F\in C_0^\infty(\Omega)$ for large $k$, $\eta_k*F\to F$ in
  $S^{1,1}(\Omega)$, and
  $R_a(\eta_k*F)=0$ by integration by parts, since the $V_j$ are
  divergence free. If $F=\varphi G$, choose
  $\varphi_k\in C_0^\infty(\Omega)$ converging to $\varphi$ in
  $\Sob(\Omega)$; then $R_a(\varphi_kG)=0$ and $\varphi_kG\to\varphi G$ in
  $S^{1,1}(\Omega)$.

  (ii), (iii) Let $F=cG$ in (ii) and $F=G$, $a=b$ in (iii). By (i),
  $R_a(F)=R_a((1-\chi_\eps)F)$, and
  \[
    R_a((1-\chi_\eps)F)=\int_\Omega(1-\chi_\eps)\big(\nH a\cdot\nH
    F+(\cL a)F\big)\dd x
    -\frac1\eps\int_{S_\eps}\chi'(\rho/\eps)\,F\,\nH a\cdot\nH\rho\dd x .
  \]
  The first integral tends to $0$ as $\eps\to0$ by dominated
  convergence. In case (ii),
  $|F|\le C\eps|G|$ on $S_\eps$; in case (iii), $|\nH b|\le C|\nabla
  b|\le C\eps$ on $S_\eps$, since $\nabla b$ is
  $C^1$ and vanishes on $\partial\Omega$. In both cases the second
  integral is bounded by
  $C\int_{S_\eps}|G|\dd x\to0$.

  (iv) Clearly $cg\in\Sob(\Omega)$, and $\chi_\eps cg$ has compact
  support in $\Omega$, hence belongs to $\Sob_0(\Omega)$
  by convolution as in (i). Moreover
  $\nH\big((1-\chi_\eps)cg\big)=(1-\chi_\eps)\nH(cg)-\eps^{-1}\chi'(\rho/\eps)\,cg\,\nH\rho$,
  and the last term is
  bounded by $C|g|\mathbf 1_{S_\eps}$. Hence $\chi_\eps cg\to cg$ in
  $\Sob(\Omega)$.
\end{proof}

\begin{lemma}\label{lem:liouville-cond}
  Let $\gamma\in C^2(\overline\Omega)$ be positive, $a=\frac12\log\gamma$, and
  $q_\gamma=\cL(\gamma^{1/2})/\gamma^{1/2}=\cL a+|\nH a|^2$.
  \begin{enumerate}[label=\textup{(\roman*)}]
    \item For $v,\psi\in\Sob(\Omega)$,
      $E_\gamma(\gamma^{-1/2}v,\gamma^{-1/2}\psi)=B_{q_\gamma}(v,\psi)-R_a(v\psi)$.
    \item $-\cL+q_\gamma$ is positive definite, and
      $u\in\Sob(\Omega)$ solves \eqref{eq:conductivity} if and only if
      $\gamma^{1/2}u$ solves $(-\cL+q_\gamma)v=0$.
  \end{enumerate}
\end{lemma}

\begin{proof}
  First, $V_j(e^a)=e^aV_ja$ and $V_j^2(e^a)=e^a\big((V_ja)^2+V_j^2a\big)$, so
  $\cL(\gamma^{1/2})=\cL(e^a)=e^a(\cL a+|\nH a|^2)$, which is the
  formula for $q_\gamma$.
  (i) Since $\gamma^{-1/2}=e^{-a}$, $\nH(e^{-a}v)=e^{-a}(\nH v-v\nH
  a)$ and $\gamma e^{-2a}=1$, we have pointwise
  \begin{align*}
    \gamma\nH(\gamma^{-1/2}v)\cdot\nH(\gamma^{-1/2}\psi)&=(\nH v-v\nH
    a)\cdot(\nH\psi-\psi\nH a)\\
    &=\nH v\cdot\nH\psi-\nH a\cdot\nH(v\psi)+|\nH a|^2v\psi .
  \end{align*}
  Integrating over $\Omega$ and comparing with
  $B_{q_\gamma}(v,\psi)=\int(\nH v\cdot\nH\psi+(\cL a+|\nH
  a|^2)v\psi)$ gives (i).

  (ii) For $v\in\Sob_0(\Omega)$, Lemma~\ref{lem:Rvanish}(i) gives
  $R_a(v^2)=0$, so
  $B_{q_\gamma}(v,v)=E_\gamma(\gamma^{-1/2}v,\gamma^{-1/2}v)>0$ if
  $v\neq0$. Multiplication by $\gamma^{\pm1/2}$ preserves
  $\Sob(\Omega)$ and $\Sob_0(\Omega)$, and for
  $\psi\in\Sob_0(\Omega)$, (i) and Lemma~\ref{lem:Rvanish}(i) give
  $B_{q_\gamma}(\gamma^{1/2}u,\psi)=E_\gamma(u,\gamma^{-1/2}\psi)$.
\end{proof}

\begin{proof}[Proof of Theorem~\ref{thm:reduction}]
  Let $a_j=\frac12\log\gamma_j$ and $g,h\in\Sob(\Omega)$. Let $u_j$
  solve \eqref{eq:conductivity} for $\gamma_j$ with
  data $\gamma_j^{-1/2}g$. By Lemma~\ref{lem:Rvanish}(iv),
  $\gamma_1^{-1/2}g-\gamma_2^{-1/2}g\in\Sob_0(\Omega)$, so $u_1$ and
  $u_2$ have the same data, and similarly
  $\gamma_1^{-1/2}h$, $\gamma_2^{-1/2}h$ define the same element of
  $\cT$. By Lemma~\ref{lem:liouville-cond},
  $v_j=\gamma_j^{1/2}u_j$ is the solution of $(-\cL+q_j)v=0$ with
  data $g$, and
  \[
    \langle\DNpot_{q_j}g,h\rangle=B_{q_j}(v_j,h)=\big\langle\DNcond_{\gamma_j}(\gamma_j^{-1/2}g),\gamma_j^{-1/2}h\big\rangle+R_{a_j}(\gamma_j^{1/2}u_jh).
  \]
  The first terms agree for $j=1,2$. For the second,
  \[
    R_{a_1}(\gamma_1^{1/2}u_1h)-R_{a_2}(\gamma_2^{1/2}u_2h)
    =R_{a_1}\big((\gamma_1^{1/2}-\gamma_2^{1/2})u_1h\big)+R_{a_1}\big(\gamma_2^{1/2}(u_1-u_2)h\big)+R_{a_1-a_2}(\gamma_2^{1/2}u_2h),
  \]
  and the three terms vanish by Lemma~\ref{lem:Rvanish}(ii), (i) and
  (iii) respectively, because
  $\gamma_1^{1/2}-\gamma_2^{1/2}$ vanishes on $\partial\Omega$,
  $u_1-u_2\in\Sob_0(\Omega)$, and $a_1-a_2$ vanishes together with
  its gradient on $\partial\Omega$. Hence $\DNpot_{q_1}=\DNpot_{q_2}$.

  If $q_1=q_2=q$, then $w_j=\gamma_j^{1/2}\in C^2(\overline\Omega)$
  satisfy $(-\cL+q)w_j=0$ in $\Omega$, and
  $w_1-w_2\in\Sob_0(\Omega)$ by Lemma~\ref{lem:Rvanish}(iv). Since
  $-\cL+q$ is positive definite, $w_1=w_2$.
\end{proof}

\begin{remark}
  For $\gamma_1\le\gamma_2$ and $u_1$ the solution for
  $\gamma_1$ with data $g$, the Dirichlet principle and
  completing a square give
  \[
    \int_\Omega\frac{\gamma_1}{\gamma_2}(\gamma_2-\gamma_1)|\nH
    u_1|^2\dd
    x\le\langle(\DNcond_{\gamma_2}-\DNcond_{\gamma_1})g,g\rangle\le\int_\Omega(\gamma_2-\gamma_1)|\nH
    u_1|^2\dd x
  \]
  (cf.\ \cite{KSS97}). Thus
  $\DNcond_{\gamma_1}=\DNcond_{\gamma_2}$ forces $\nH u_1=0$
  a.e.\ on $\{\gamma_2>\gamma_1\}$ for every
  solution $u_1$. Unlike the Schr\"odinger case, where the
  solution with data $1$ is positive, we
  know no way to exclude this without a unique continuation property for
  \eqref{eq:conductivity}, and we do not know whether ordered
  conductivities are determined by
  their DN maps.
\end{remark}

\section*{Use of AI tools}
This paper was produced with assistance from Claude
Opus~5.5, used for the search and check of
citations and references.
A subsequent review with ChatGpt helped to rearrange the material and
improve grammar. The author takes
responsibility for the manuscript.


\begin{thebibliography}{99}

  \bibitem{Ale88} G.~Alessandrini, Stable determination of
  conductivity by boundary
  measurements, \emph{Appl. Anal.} \textbf{27} (1988), 153--172.

  \bibitem{Bal03} Z.~M.~Balogh, Size of characteristic sets and
  functions with prescribed
  gradient, \emph{J. Reine Angew. Math.} \textbf{564} (2003), 63--83.

  \bibitem{BCT26} G.~Barbatis, M.~Chatzakou, A.~Tertikas, Geometric
  Hardy inequalities on the
  Heisenberg groups via convexity, \emph{J. Funct. Anal.}
  \textbf{291} (2026), no.~3,
  article 111512.
  \href{https://doi.org/10.1016/j.jfa.2026.111512}{doi:10.1016/j.jfa.2026.111512}.

  \bibitem{BIY15} E.~Bl\aa sten, O.~Yu.~Imanuvilov, M.~Yamamoto,
  Stability and uniqueness for a
  two-dimensional inverse boundary value problem for less regular potentials,
  \emph{Inverse Probl. Imaging} \textbf{9} (2015), no.~3, 709--723;
  arXiv:1504.02207.

  \bibitem{Bon69} J.-M.~Bony, Principe du maximum, in\'egalit\'e de
  Harnack et unicit\'e du
  probl\`eme de Cauchy pour les op\'erateurs elliptiques
  d\'eg\'en\'er\'es, \emph{Ann. Inst.
  Fourier (Grenoble)} \textbf{19} (1969), no.~1, 277--304.

  \bibitem{Bro01} R.~M.~Brown, Recovering the conductivity at the
  boundary from the Dirichlet to
  Neumann map: a pointwise result, \emph{J. Inverse Ill-Posed Probl.}
  \textbf{9} (2001), no.~6,
  567--574.

  \bibitem{Bro09} R.~M.~Brown, \emph{Lecture notes: harmonic analysis},
  University of Kentucky, 2009, \S12.1.
  \url{https://www.ms.uky.edu/~rbrown/courses/ma773.s.08/notes.pdf}.

  \bibitem{Buk08} A.~L.~Bukhgeim, Recovering a potential from
  Cauchy data in the
  two-dimensional case, \emph{J. Inverse Ill-Posed Probl.}
  \textbf{16} (2008), 19--33.

  \bibitem{Cal80} A.~P.~Calder\'on, On an inverse boundary value problem, in
  \emph{Seminar on Numerical Analysis and its Applications to
  Continuum Physics},
  Sociedade Brasileira de Matem\'atica, Rio de Janeiro, 1980, 65--73.

  \bibitem{DGP09} D.~Danielli, N.~Garofalo, N.~C.~Phuc, Inequalities
  of Hardy--Sobolev type in
  Carnot--Carath\'eodory spaces, in: \emph{Sobolev Spaces in
  Mathematics I}, Int. Math. Ser.
  (N.~Y.) 8, Springer, New York, 2009, 117--151. arXiv:0804.2833.

  \bibitem{Der72} M.~Derridj, Sur un th\'eor\`eme de traces,
  \emph{Ann. Inst. Fourier
  (Grenoble)} \textbf{22} (1972), no.~2, 73--83.

  \bibitem{DKSU09} D.~Dos Santos Ferreira, C.~E.~Kenig, M.~Salo,
  G.~Uhlmann, Limiting Carleman
  weights and anisotropic inverse problems, \emph{Invent. Math.}
  \textbf{178} (2009), 119--171.

  \bibitem{DKLS16} D.~Dos Santos Ferreira, Y.~Kurylev, M.~Lassas,
  M.~Salo, The Calder\'on
  problem in transversally anisotropic geometries, \emph{J. Eur.
  Math. Soc. (JEMS)} \textbf{18}
  (2016), 2579--2626.

  \bibitem{FS74} G.~B.~Folland, E.~M.~Stein, Estimates for the
  $\bar\partial_b$ complex and analysis
  on the Heisenberg group, \emph{Comm. Pure Appl. Math.} \textbf{27}
  (1974), 429--522.

  \bibitem{FSSC96} B.~Franchi, R.~Serapioni, F.~Serra Cassano,
  Meyers--Serrin type theorems and
  relaxation of variational integrals depending on vector fields,
  \emph{Houston J. Math.}
  \textbf{22} (1996), no.~4, 859--890.

  \bibitem{Geb08} B.~Gebauer, Localized potentials in electrical
  impedance tomography,
  \emph{Inverse Probl. Imaging} \textbf{2} (2008), no.~2, 251--269.

  \bibitem{GT} D.~Gilbarg, N.~S.~Trudinger, \emph{Elliptic Partial
    Differential Equations of
  Second Order}, 2nd ed., Springer, Berlin, 1983.

  \bibitem{Har09} B.~Harrach, On uniqueness in diffuse optical
  tomography, \emph{Inverse
  Problems} \textbf{25} (2009), 055010.

  %
  \bibitem{Hor67} L.~H\"ormander, Hypoelliptic second order
  differential equations, \emph{Acta
  Math.} \textbf{119} (1967), 147--171.

  \bibitem{Hor83} L.~H\"ormander, \emph{The Analysis of Linear
    Partial Differential Operators
  I}, Springer, Berlin, 1983.

  \bibitem{Jer81} D.~S.~Jerison, The Dirichlet problem for the Kohn
  Laplacian on the Heisenberg
  group, I and II, \emph{J. Funct. Anal.} \textbf{43} (1981), 97--142
  and 224--257.

  \bibitem{Jer86} D.~Jerison, The Poincar\'e inequality for vector
  fields satisfying
  H\"ormander's condition, \emph{Duke Math. J.} \textbf{53} (1986),
  no.~2, 503--523.

  \bibitem{KSS97} H.~Kang, J.~K.~Seo, D.~Sheen, The inverse
  conductivity problem with one
  measurement: stability and estimation of size, \emph{SIAM J. Math.
  Anal.} \textbf{28}
  (1997), no.~6, 1389--1405.

  \bibitem{KSU07} C.~E.~Kenig, J.~Sj\"ostrand, G.~Uhlmann, The
  Calder\'on problem with partial
  data, \emph{Ann. of Math.} \textbf{165} (2007), 567--591.

  \bibitem{KV84} R.~Kohn, M.~Vogelius, Determining conductivity by
  boundary measurements,
  \emph{Comm. Pure Appl. Math.} \textbf{37} (1984), 289--298.

  \bibitem{KV85} R.~Kohn, M.~Vogelius, Determining conductivity by
  boundary measurements II.
  Interior results, \emph{Comm. Pure Appl. Math.} \textbf{38}
  (1985), 643--667.

  \bibitem{Lar16} S.~Larson, Geometric Hardy inequalities for the
  sub-elliptic Laplacian on
  convex domains in the Heisenberg group, \emph{Bull. Math. Sci.}
  \textbf{6} (2016), no.~3,
  335--352.

  \bibitem{RSS20} M.~Ruzhansky, B.~Sabitbek, D.~Suragan, Geometric
  Hardy and Hardy--Sobolev
  inequalities on Heisenberg groups, \emph{Bull. Math. Sci.}
  \textbf{10} (2020), no.~3, 2050016.

  \bibitem{Sal24} M.~Salo,
  \href{https://doi.org/10.1515/9783111337487-003}{On geometric
  inverse problems and microlocal analysis},
  in \emph{Microlocal Analysis and Inverse Problems in Tomography
  and Geometry},
  De Gruyter, Berlin, 2024, 77--138.
  Preprint: \href{https://arxiv.org/abs/2312.08123}{arXiv:2312.08123}.

  \bibitem{Sch90} T.~Schonbek, On products of harmonic polynomials,
  \emph{Proc. Amer. Math. Soc.} \textbf{110} (1990),
  no.~2, 371--375.

  \bibitem{SU87} J.~Sylvester, G.~Uhlmann, A global uniqueness
  theorem for an inverse boundary
  value problem, \emph{Ann. of Math.} \textbf{125} (1987), 153--169.

  \bibitem{SU88} J.~Sylvester, G.~Uhlmann, Inverse boundary value
  problems at the
  boundary---continuous dependence, \emph{Comm. Pure Appl. Math.}
  \textbf{41} (1988), 197--219.

  \bibitem{Uhl98} G.~Uhlmann, Inverse boundary value problems for
  partial differential
  equations, \emph{Doc. Math.}, Extra Vol. ICM 1998, III, 77--86.

\end{thebibliography}
\end{document}